\documentclass[12 pt]{amsart}

\usepackage{amssymb, amsmath, amsfonts, amsthm, graphicx}
\usepackage[hmargin=1 in, vmargin = 1 in]{geometry} 
\usepackage{enumitem}
\usepackage{mathrsfs} 

\theoremstyle{plain}
\newtheorem{theorem}{Theorem}[section]
\newtheorem{lemma}[theorem]{Lemma}
\newtheorem{proposition}[theorem]{Proposition}
\newtheorem{conjecture}[theorem]{Conjecture}

\theoremstyle{definition}
\newtheorem{definition}[theorem]{Definition}
\newtheorem{example}[theorem]{Example}
\newtheorem{algorithm}{Algorithm}
\newtheorem{remark}[theorem]{Remark}

\newcommand{\s}{\sigma}
\newcommand{\q}{\tau}
\renewcommand{\a}{\alpha}
\newcommand{\1}{^{-1}}
\newcommand{\p}{\Phi}
\renewcommand{\b}{\beta}
\newcommand{\g}{\gamma}
\renewcommand{\l}{\ell}
\newcommand{\y}{\eta}
\renewcommand{\th}{\theta}
\renewcommand{\c}{\cdots}
\newcommand{\jo}{\vee_R}
\newcommand{\jd}{\vee_D}
\newcommand{\jb}{\vee_B}
\newcommand{\w}{\leq_R}
\newcommand{\wD}{\leq_D}
\newcommand{\wB}{\leq_B}
\newcommand{\B}{\mathscr{B}(\Phi^+)}
\newcommand{\Inv}{\mathrm{Inv}}
\renewcommand{\t}[2]{\left(
        #1\ #2
    \right)}

\renewcommand{\r}{\rho}
\renewcommand{\o}[1]{\noverline{#1}}
\newcommand{\Neg}{\mathrm{Neg}}
\newcommand{\Nsp}{\mathrm{Nsp}}
\newcommand{\bncut}[1]{(B_{#1},B^*_{#1})}
\newcommand{\dncut}[1]{(D_{#1},D^*_{#1})}

\usepackage{mathtools}
\newcommand\nindent{.5pt}
\newcommand\noverline[1]{%
  \kern\nindent\overline{\kern-\nindent#1\kern-\nindent}\kern\nindent}


\title[Bruhat Paths and Joins in Weak Orders of Types $B$ and $D$]{Bruhat Paths and Joins in Weak Orders of Types $B$ and $D$}
\author{Riccardo Biagioli}
\address{Department of Mathematics, University of Bologna, Bologna, Italy}
\email{riccardo.biagioli2@unibo.it}
\author{Lorenzo Perrone}
\address{Department of Mathematics, University of Bologna, Bologna, Italy}
\email{lorenzo.perrone8@unibo.it}

\begin{document}


\begin{abstract}
We present algorithms for computing the join of two elements in the weak order of the hyperoctahedral group and the group of even signed permutations. This extends to Coxeter groups of types $B$ and $D$ an algorithm of Markowsky for computing joins in the symmetric group. We also provide explicit combinatorial descriptions of these joins in terms of inversions, negative entries and negative sum pairs. As an application of these descriptions, we construct palindromic Bruhat paths and prove a conjecture of Dyer for Coxeter groups of types $B$ and $D$.
\end{abstract}


\maketitle

\section{Introduction}


The \emph{(right) weak order} on a Coxeter system $(W,S)$ is a partial order defined by the prefix property: for any $u,v\in W$, we have $u\w v$ if and only if a reduced expression of $u$ is a prefix of a reduced expression of $v$. 
Let $T=\cup_{w\in W}wSw\1$ be the set of \emph{reflections} of $(W,S)$, and $T_L(w)=\{t\in T\mid \l(tw)<\l(w)\}$ be the   \emph{left-reflection set} of an element $w\in W$.
The weak order can also be characterized in terms of left-reflection sets, namely 
$$u\w v \ \text{if and only if} \ T_L(u)\subseteq T_L(v).$$ 
The poset $(W,\w)$ is a complete meet-semilattice, and it is a complete lattice whenever the group $W$ is finite. On the other hand, it is never a lattice when $W$ is infinite.
For further details on $(W,\w)$, we refer the reader to \cite{bjorner2005combinatorics}.
\smallskip

In \cite{dyer_2019}, Dyer introduced the \emph{extended weak order}, a natural generalization of the weak order to arbitrary Coxeter groups.
The extended weak order is defined on the set $\B$ of biclosed subsets of the positive root system $\Phi^+$. A subset $A\subseteq\Phi^+$ is said to be \emph{closed} if $\{a\alpha+b\beta\mid a,b\in\mathbb{R}_{\ge0}\}\cap\Phi^+\subseteq A$ for all $\alpha,\beta\in A$; \emph{coclosed} if its complement in $\Phi^+$ is closed; and \emph{biclosed} if it is both closed and coclosed. 
The extended weak order is simply the inclusion order on $\B$. It generalizes the weak order in the sense that, when $W$ is finite, the two posets are isomorphic, whereas when $W$ is infinite, $(W,\w)$ is isomorphic to an order ideal of $(\B,\subseteq)$.
It is easy to see that the \emph{inversion set} of an element $w\in W$, $\p_w=\p^+\cap w(\p^-)=\{\a\in\p^+\mid \exists\b\in\p^-,\ \a=w(\b)\}$, is biclosed. 
In fact, the sets $\p_w$ are the only finite biclosed subsets (see \cite[\S4.1]{dyer_2019}), and they correspond to left-reflection sets via the classical bijection between positive roots and reflections (see \cite[\S1.14]{Humphreys}). 
In particular, $\p_w$ corresponds to $T_L(w)$. 
\smallskip

One of the main motivations for introducing the extended weak order is Dyer's conjecture that $(\B,\subseteq)$ is always a lattice. 
This conjecture has been verified for affine Coxeter groups in \cite{barkley2023affine} and for all rank-$3$ Coxeter groups in \cite{barkley2026extendedweakorderrank}. 
In the same paper \cite{dyer_2019}, Dyer formulated a second conjecture concerning the join operation in the extended weak order. 
This proposed description has been established for Coxeter groups of types $I_2(m)$ and $A$ in \cite{BP_JOC}, while its validity for the exceptional types $H_3$ and $F_4$ has been verified computationally using SageMath~\cite{sagemath}. 
We refer the reader to \cite[\S2.8]{dyer_2019} for the original formulation of this second conjecture. In what follows,  we adopt a more recent reformulation involving the notion of \emph{Bruhat preclosure}, introduced by Dermenjian in \cite{dermenjian2025bruhatpreclosure}.
\smallskip

For a Coxeter system $(W,S)$, let $B(W)$ denote the {\em Bruhat graph} of $W$, namely the directed graph with vertex set $W$ in which there is an edge $u\xrightarrow{t}v$, labeled by $t\in T$, whenever $v=tu$ and $\l(u)<\l(v)$.

\begin{definition}[$A$-Bruhat path]
    Let $A\subseteq T$. An $A$-\emph{Bruhat path} 
    is a directed path in $B(W)$ that starts at the identity element $e$ of $W$ and whose edges are labeled by reflections belonging to $A$. 
    If $A=T_L(u)\cup T_L(v)$ for some $u,v\in W$, we also refer to such paths as $(u,v)$-Bruhat paths.
\end{definition}

Notice that Dermenjian in~\cite{dermenjian2025bruhatpreclosure} uses the right-handed convention for Bruhat graphs, whereas throughout this paper reflections are multiplied on the left.

\begin{definition}[Bruhat preclosure]
    Let $A\subseteq T$. The {\em Bruhat preclosure} of $A$ is the set 
    $$\overline{A}=\{t\in T\mid \text{there exists an $A$-Bruhat path from }e \text{ to }t\}.$$
If $A=\overline{A}$, then $A$ is said to be \emph{preclosed}.
\end{definition}

Bruhat preclosure is not a closure operator: although it satisfies
\begin{itemize}
    \item $A \subseteq \overline{A}$, for any $A\subseteq T$,
    \item $A \subseteq B$ implies $\overline{A}\subseteq \overline{B}$ for any $A,B\subseteq T$,
\end{itemize}
in general $\overline{A}\neq\overline{\overline{A}}$. 
Examples exhibiting this phenomenon in the exceptional types $H_3$ and $F_4$ are given in \cite{dermenjian2025bruhatpreclosure}.

For finite Coxeter groups, Dyer’s conjecture~\cite[\S 2.8]{dyer_2019}  can be reformulated as follows.

\begin{conjecture}\label{conjecture}
    Let $W$ be a finite Coxeter group and $u,v\in W$. Then
        $$T_L(u\jo v)=\overline{T_L(u)\cup T_L(v)}.$$
\end{conjecture}

Computing joins in the weak order is, in general, a difficult problem. 
Conjecture~\ref{conjecture} predicts a striking connection between the join operation and Bruhat reachability: the left-reflection set of the join $u\jo v$ is precisely the set of reflections reachable by $(u,v)$-Bruhat paths.
\smallskip

The main objective of this paper is to provide an explicit combinatorial description of joins in the Coxeter groups of types $B$ and $D$.
Our approach is based on the combinatorics of signed permutations. 
More precisely, we develop recursive algorithms that compute joins from the complete notation of signed permutations and derive explicit formulas expressing the classical statistics of inversions, negative entries, and negative sum pairs of a join directly in terms of the corresponding statistics of the two given elements.
In contrast to root-theoretic approaches, our methods are entirely constructive and algorithmic. 
They lead to explicit descriptions of the left-reflection sets of joins and provide effective procedures for their computation. 
As an application, we construct palindromic $(u,v)$-Bruhat paths reaching every reflection in $T_L(u\jo v)$, thereby proving Conjecture~\ref{conjecture} for Coxeter groups of types $B$ and $D$.
\smallskip

The paper is organized as follows. In Section~\ref{sec:back}, we review preliminary notions on the combinatorics of signed permutations. In Section~\ref{sec_alg}, we develop recursive algorithms for computing joins of signed permutations in types $B$ and $D$, extending Markowsky's construction for the symmetric group. 
In Section~\ref{sec_stat}, we derive explicit formulas for inversions, negative entries, and negative sum pairs of the join of two signed or even signed permutations. Finally, in Section~\ref{sec_paths}, we use these combinatorial descriptions to construct palindromic Bruhat paths and deduce Conjecture~\ref{conjecture} for types $B$ and $D$. 

Before concluding this introduction, we note that, after a preliminary version of the present paper was presented at GASCom 2026~\cite{BP_Gascom26}, and after we had already obtained all the results of this paper, two preprints~\cite{GPX,Lim} appeared on arXiv establishing Dyer's conjecture in substantially more general settings. As stated by their authors, these two articles were developed with the assistance of AI tools. A comparison between these works and the results of the present paper is given in Section~\ref{sec:remarks}.


\section{Background on the combinatorics of types $B$ and $D$}\label{sec:back}


In this section, we recall some basic facts about the combinatorics of Coxeter groups of types $B$ and $D$; we refer the reader to \cite[\S8.1-\S8.2]{bjorner2005combinatorics} for any undefined notation. We use the subscripts $B$ and $D$ to specify the Coxeter type when needed; thus, for example, $T_L(w)$ becomes $T_B(w)$ or $T_D(w)$, and we write $\wB$, $\wD$, $\jb$, and $\jd$ for the corresponding weak orders and join operations.
\smallskip

\begin{figure}[h]
    \centering
    \includegraphics[scale=1.0]{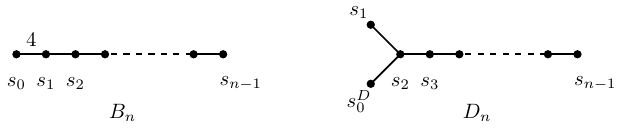}
    \caption{The Coxeter graphs of types $B_n$ and $D_n$.}
    \label{fig:B_n_graph}
\end{figure}

The Coxeter group of type $B_n$, whose Coxeter graph is displayed in Figure~\ref{fig:B_n_graph}, is called the \emph{hyperoctahedral group}, since it is isomorphic to the symmetry group of the hyperoctahedron. It admits a standard combinatorial realization as the group $S^B_n$ of signed permutations, namely the set of bijections $\s:[\pm n]\rightarrow [\pm n]$ satisfying the symmetry property $\s(-a)=-\s(a)$ for every $a\in[n]$, where $[n]=\{1,2,\ldots,n\}$ and $[\pm n]=\{-n,\ldots,-1,1,\ldots, n\}$.

To avoid the use of minus signs, we write $\o{i}$ instead of $-i$. Given $i,j\in[\pm n]$, with $i\neq\pm j$ we denote by $\t{i}{j}\in S^B_n$ the \emph{transposition} that swaps $i$ with $j$ and $\o{i}$ with $\o{j}$, and by $\t{i}{\o{i}}$ the transposition that exchanges $i$ with $\o{i}$. 
Naturally, $\t{i}{j}$, $\t{j}{i}$, $\t{\o{i}}{\o{j}}$, and $\t{\o{j}}{\o{i}}$ all represent the same signed permutation. Under this combinatorial interpretation, the set of Coxeter generators of $S^B_n$ is customarily taken to be $S_B=\{s_0\!=\!\t{1}{\o{1}},s_1\!=\!\t{1}{2},\ldots,s_{n-1}\!=\!\t{n-1}{n}\}$.

Throughout the paper, we will make use of both the \emph{complete notation} of a signed permutation $\s=\s(\o{n})\c\s(\o{1})\s(1)\c\s(n)$ and its \emph{window notation} $\s=\s(1)\s(2)\cdots\s(n)$, which exploits the symmetry $\s(\o{i})=\o{\s(i)}$. We will specify which notation is being used only when strictly necessary. 

We now recall three classical statistics associated with a signed permutation $\s\in S^B_n$:
\begin{itemize}
    \item $\Inv(\s)=\{(i,j)\in [n]\times[n]\mid i<j, \s(i)>\s(j)\}$ is the set of \emph{inversions} of $\s$;
    \item $\Neg(\s)=\{i\in [n]\mid \s(i)<0\}$ is the set of \emph{negative entries} of $\s$;
    \item $\Nsp(\s)=\{\{i,j\}\subseteq [n]\mid i\neq j, \s(i)+\s(j)<0 \}$ is the set of \emph{negative sum pairs} of $\s$.
\end{itemize}

In the hyperoctahedral group $S^B_n$, the set of reflections corresponds to the set of transpositions $T_B=\{\t{i}{j}\mid 1 \leq i < |j| \leq n\} \sqcup \{ \t{i}{\bar{i}} \mid i \in [n]\}$.  The above statistics allow us to express  the Coxeter length and the left-reflection set of $\s\in S^B_n$ combinatorially as follows:
\begin{align}
\l_B(\s)& =|\Inv(\s)|+|\Neg(\s)|+|\Nsp(\s)|=|\Inv(\s)|+\sum_{i\in \Neg(\s)} \o{\s(i)}, \nonumber \\
T_B(\s) & = \{\!\t{i}{j}\!\mid\! (i,j)\!\in\!\Inv(\s\1)\!  \}\!\sqcup\! \{\!\t{i}{\o{i}}\!\mid\! i\!\in\! \Neg(\s\1)\! \}\!\sqcup\! \{\!\t{i}{\o{j}}\!\mid\! \{i,j\}\!\in\!\Nsp(\s\1)\! \}, \label{eq:left_ref_B}
\end{align}
a proof of which can be found in \cite{bjorner2005combinatorics,Yu2024}. 
\smallskip

Similarly, the Coxeter group of type $D_n$ can be realized as the index-two subgroup $S^D_n < S^B_n$ of \emph{even signed permutations}, consisting of all signed permutations with an even number of negative entries. Under this realization, its standard set of Coxeter generators is $S_D=\{s_0^D\!=\!\t{1}{\o{2}},s_1\!=\!\t{1}{2},\ldots,s_{n-1}\!=\!\t{n-1}{n}\}$, while its set of reflections is given by $T_D = \{\t{i}{j}\mid 1 \leq i < |j| \leq n\}$. Moreover, for any $\s\in S^D_n$, the Coxeter length and the left-reflection set simplify respectively to
\begin{align}
\l_D(\s)&=|\Inv(\s)|+|\Nsp(\s)|, \nonumber \\
T_D(\s)&= \{\!\t{i}{j}\!\mid\! (i,j)\!\in\!\Inv(\s\1)\!  \}\!\sqcup\! \{\!\t{i}{\o{j}}\!\mid\! \{i,j\}\!\in\!\Nsp(\s\1)\! \}.\label{eq:left_ref_D}
\end{align}

In what follows, we will frequently classify reflections according to the decompositions above. Specifically, we say that a reflection $t=\t{i}{j}$ (in either $T_B$ or $T_D$) is of \emph{$\Inv$-type} if $i\cdot j>0$, of \emph{$\Neg$-type} if $i=\o{j}$, and of \emph{$\Nsp$-type} otherwise. Clearly, $T_D$ contains no reflections of $\Neg$-type.

Finally, observe that~\eqref{eq:left_ref_B} and~\eqref{eq:left_ref_D} yield a convenient characterization of the right weak order on $S^B_n$ and $S_n^D$ in terms of statistics:
\begin{align*}
\s\wB\q & \iff \Inv(\s\1)\subseteq\Inv(\q\1),\ \Neg(\s\1)\subseteq\Neg(\q\1), \ \text{and} \ \Nsp(\s\1)\subseteq\Nsp(\q\1);\\
\s\wD\q & \iff \Inv(\s\1)\subseteq\Inv(\q\1) \ \text{and} \ \Nsp(\s\1)\subseteq\Nsp(\q\1).
\end{align*}


\section{Algorithms}\label{sec_alg}


In this section, we generalize the algorithm described in \cite[\S 2]{markowsky1994permutation} to compute the join of two elements in $(S^B_n,\wB)$ and in $(S^D_n,\wD)$. 

\subsection{Type $B$}

\begin{definition}[$B$-cut]
    The {\em $B$-cut} of $\s \in S^B_n$ is the pair of strings $\bncut{\s}$, where $B_\s$ and $B^*_\s$ consist of all entries different from $\o{n}$ appearing, respectively, on the left and on the right of the entry $n$ in the complete notation of $\s$.
    More precisely, if $k:=|\s\1(n)|$, we have:
    \begin{enumerate}[label=(\roman*)]
        \item if $\s\1(n)<0$, then
         \begin{equation*}
        \begin{split}
            &B_\s=\s(\o{n})\s(\o{n-1})\c\s(\o{k+1}),\\
            &B_\s^*=\s(\o{k-1})\c\s(\o{1})\s(1)\c\s(k-1)\s(k+1)\c\s(n);
            \end{split}
        \end{equation*}
        \item if $\s\1(n)>0$, then
        \begin{equation*}
        \begin{split}              
            &B_\s=\s(\o{n})\s(\o{n-1})\c\s(\o{k+1})\s(\o{k-1})\c\s(\o{1})\s(1)\c\s(k-1),\\
            &B_\s^*=\s(k+1)\c\s(n).
            \end{split}
            \end{equation*}
    \end{enumerate}
The $B$-cut gives rise to a map $\r:S^B_n\rightarrow S^B_{n-1}$, defined by $\r(\s):=B_\s B^*_\s\in S^B_{n-1}.$ 
For brevity, we write $\r_\s$ instead of $\r(\s)$, and we have, for $k\in[n-1]$,
    \begin{equation*}
        \r_\s(k)=\begin{cases}
        \s(k),\quad&\emph{if }0<k<|\s\1(n)|,\\
        \s(k+1),&\emph{if }|\s\1(n)|\leq k\leq n-1.
    \end{cases}
    \end{equation*}
\end{definition}

\begin{example}
    Consider $\s=\o{3}4\o{1}\o{2}21\o{4}3$ and $\q=2\o{1}\o{4}3\o{3}41\o{2}$ in $S^B_4$. Their $B$-cuts are 
    $$\bncut{\s}=(\o{3},\o{1}\o{2}213),\qquad \bncut{\q}=(2\o{1}3\o{3},1\o{2}).$$
\end{example}

\begin{remark}
    Note that the $B$-cut of a signed permutation $\s\in S^B_n$ determines it uniquely except when $\s\1(n)=\pm 1$, in which case the sign of the entry $\pm n$ is not encoded in the cut. For instance, $\s=4\o{1}3\o{2}$ and $\q=\o{4}\o{1}3\o{2}$ share the same $B$-cut, but they differ in the sign of the entry $4$.
\end{remark}

The following lemma shows that the map $\r$ preserves all inversions, negative entries, and negative sum pairs not involving $n$; note, however, that $\r$ does not commute with taking inverses: in general, $\r_\s\1 \neq \r_{\s\1}$. For instance, if $\s = 2431$, then $\r_\s\1 = 312 \neq 132 = \r_{\s\1}$.

\begin{lemma}\label{lem:n_cut_Inv_Neg_Nsp}
Let $\s\in S^B_n$. Then
    \begin{align*}
        \Inv(\r_\s\1)&=\Inv(\s\1)\setminus\{(k,n)\mid k\in[n-1]\},\\
        \Neg(\r_\s\1)&=\Neg(\s\1)\setminus\{n\},\\
        \Nsp(\r_\s\1)&=\Nsp(\s\1)\setminus\{\{k,n\}\mid k\in[n-1]\}.
    \end{align*}
\end{lemma}

\begin{proof}
We use the following elementary characterizations, which follow directly
from the complete notation of $\s$. For $1\leq i<j\leq n$, we have:

\begin{enumerate}[label=(\roman*)]
\item\label{it:inv} $(i,j)\in\Inv(\s\1)$ if and only if $j$ appears before $i$ in the complete notation of $\s$; 
\item\label{it:neg} $i\in\Neg(\s\1)$ if and only if $i$ appears before $\o i$ in the complete notation of $\s$; 
\item\label{it:nsp} $\{i,j\}\in\Nsp(\s\1)$ if and only if $i$ appears before $\o j$ in the complete notation of $\s$. 
\end{enumerate}

Note that the complete notation of $\r_\s$ is obtained from that of $\s$ by deleting the entries $n$ and $\o{n}$ and preserving the relative order of all remaining entries. 
Therefore, when passing from $\sigma$
to $\rho_\sigma$, all inversions, negative entries and negative sum pairs not
involving $n$ are preserved, whereas precisely those involving $n$ are removed, which proves the claim.
\end{proof}

\begin{example}\label{exp:cut}
    Consider $\s=31\o{5}\o{4}2\in S^B_5$. Then $\s\1=251\o{4}\o{3}$, so we can compute its statistics: $\Inv(\s\1)=\{(1,3),(1,4),(1,5),(2,3),(2,4),(2,5),(3,4),(3,5)\}$, $\Neg(\s\1)=\{4,5\}$ and $\Nsp(\s\1)=\{\{1,4\},\{1,5\},\{3,4\},\{3,5\},\{4,5\}\}$. Moreover, $\r_\s=31\o{4}2$ and $\r_\s\1=241\o{3}$. Therefore, we see that $\Inv(\r_\s\1)=\{(1,3),(1,4),(2,3),(2,4),(3,4)\}$, $\Neg(\r_\s\1)=\{4\}$ and $\Nsp(\r_\s\1)=\{\{1,4\},\{3,4\}\}$, as stated in Lemma~\ref{lem:n_cut_Inv_Neg_Nsp}.
\end{example} 

For simplicity, we identify strings with their underlying sets of elements. In particular,  given two strings $B=b_1b_2\c b_k$ and $B'=b'_1b'_2 \c b'_h$, we write $B \subseteq B'$ to mean that $\{b_1,\ldots,b_k\} \subseteq \{b'_1,\ldots,b'_h\}$. Similarly, $B \cup B'$ denotes the set $\{b_1,\ldots,b_k\} \cup \{b'_1,\ldots,b'_h\}$.
\smallskip

The next proposition highlights some properties of the $B$-cut of a signed permutation and the map $\rho$, in connection with the weak order. These results will be crucial in the proof of Theorem~\ref{thm:join}.

\begin{proposition}\label{prop:invarianza}
    Let $\s,\q\in S^B_n$ and suppose that $\s\wB\q$. Then
    \begin{enumerate}[label=(\roman*)]
        \item $B^*_\s\subseteq B^*_\q$;
        \item the map $\r$ is order-preserving, that is, $\r_\s\wB\r_\q$.
    \end{enumerate}
\end{proposition}

\begin{proof}
    Consider $k\in B^*_\s$, i.e. $k$ appears on the right of $n$ in the complete notation of $\s$. 
    If $k>0$, then $(k,n)\in \Inv(\s\1)$ and, since $\s\wB\q$, we have $\Inv(\s\1)\subseteq \Inv(\q\1)$, so $(k,n)\in\Inv(\q\1)$, which implies $k\in B^*_\q$. 
    Now suppose $k<0$ and note that the assumption $k\in B^*_\s$ implies $\s\1(\o{k})+\s\1(n)<0$, that is, $\{\o{k},n\}\in \Nsp(\s\1)\subseteq\Nsp(\q\1)$. Therefore, $\q\1(\o{k})+\q\1(n)<0$, implying $k\in B^*_\q$ and concluding the proof of \emph{(i)}.

    To prove \emph{(ii)}, it is sufficient to observe that Lemma~\ref{lem:n_cut_Inv_Neg_Nsp} together with the assumption $\s\wB\q$ yields
    \begin{align*}
         \Inv(\r_\s\1)&=\Inv(\s\1)\setminus\{(k,n)\mid k\in[n-1]\}\\
         &\subseteq\Inv(\q\1)\setminus\{(k,n)\mid k\in[n-1]\}=\Inv(\r_\q\1),\\[1mm]
         \Neg(\r_\s\1)&=\Neg(\s\1)\setminus\{n\}\subseteq\Neg(\q\1)\setminus\{n\}=\Neg(\r_\q\1),\\[1mm]
         \Nsp(\r_\s\1)&=\Nsp(\s\1)\setminus\{\{k,n\}\mid k\in[n-1]\}\\
         &\subseteq\Nsp(\q\1)\setminus\{\{k,n\}\mid k\in[n-1]\}=\Nsp(\r_\q\1).
    \end{align*}
    Hence, $\r_\s\wB\r_\q$.
\end{proof}

The converse of Proposition~\ref{prop:invarianza}\emph{(i)} does not hold. 
Indeed, let $\s=34\o{1}2$ and $\q=1\o{4}23$, whose $B$-cuts are $\bncut{\s}=(\o{2}1\o{3}3,\o{1}2)$ and $\bncut{\q}=(\o{2}\o{3},\o{1}123)$. Then $B^*_\s\subseteq B^*_\q$, but $\s\nleq_B \q$, since, for instance, $1\in\Neg(\s\1)\setminus\Neg(\q\1)$.
\smallskip

We now describe an algorithm that, given $\s,\q\in S^B_n$, produces a signed permutation $J_B(\s,\q)$. 
In the following description, we use the complete notation for signed permutations and $\r_\s^i$ denotes the result of applying $\r$ to $\s$ $i$ times.
Naturally, applying $\r$ repeatedly to a signed permutation $\s\in S^B_n$ removes $\pm n$, then $\pm (n-1)$ and so on, from its complete notation. 
Hence, $\rho_\sigma^{i}$ is an element of $S_{n-i}^B$.
\begin{definition}
    Given $\s\in S^B_n$, we define, for $i>1$,
\[
H_i^\sigma
=
\{a\in[\pm(i-1)] \mid \sigma^{-1}(a)>\sigma^{-1}(i)\}.
\]
\end{definition}

\begin{example}
    For $\s$ as in Example~\ref{exp:cut}, we get
    $$H_2^\s=\emptyset,\quad H_3^\s=\{1,2\},\quad H_4^\s=\{\o{3},\o{1},1,2,3\},\quad H_5^\s=\{\o{4},\o{3},\o{1},1,2,3\}.$$
\end{example}

\begin{remark}\label{rmk:} Since $\rho^{n-i}$ removes all entries with absolute value greater than $i$ while preserving the relative order of the remaining ones, the set $H_i^\sigma$ coincides with the underlying set of the string $B^*_{\r_\s^{n-i}}$. Therefore, by Lemma~\ref{lem:n_cut_Inv_Neg_Nsp}, we have 
\begin{enumerate}[label=(\roman*)]
        \item $h\in H_i^\sigma  \iff (h,i)\in \Inv((\r_\s^{n-i})\1)$; 
        \item $|H_i^\sigma|\ge i-1  \iff i\in \Neg((\r_\s^{n-i})\1)$;
        \item $\bar h\in H_i^\sigma  \iff \{h,i\}\in \Nsp((\r_\s^{n-i})\1)$.
    \end{enumerate}
Statements (i) and (iii) follow directly from Lemma~\ref{lem:n_cut_Inv_Neg_Nsp} and the definition of $H^\sigma_i$. 
For (ii), observe that for every $a\in[i-1]$, exactly one of $a$ and $\bar a$ lies on the right of $i$ in the complete notation of $\sigma$. 
Hence, $i$ appears before $\bar i$ if and only if at least $i-1$ elements lie on the right of $i$, that is, if and only if $|H^\sigma_i|\ge i-1$. 
\end{remark}

\begin{algorithm}\label{alg:algoB}
Given $\s,\q\in S^B_n$, we recursively construct a sequence
\[
\pi_1,\pi_2,\ldots,\pi_n,
\]
where \(\pi_i\in S_i^B\). We denote by $J_B(\sigma,\tau)=\pi_n$ the final output of the algorithm.
\smallskip

\noindent \textbf{Step 1: Initialization.} Set
\[
\pi_1=
\begin{cases}
\overline{1}1, & \text{if } \sigma^{-1}(1)>0
\text{ and } \tau^{-1}(1)>0,\\[2mm]
1\overline{1}, & \text{otherwise.}
\end{cases}
\]

\noindent\textbf{Step 2: Recursive construction.} For $i=2,3,\ldots,n$, assume that \(\pi_{i-1}\in S_{i-1}^B\) has already been constructed. Let
\[
H_i:=H_i^\sigma\cup H_i^\tau.
\]
We define \(C_{i-1}^*\) to be the shortest suffix of \(\pi_{i-1}=C_{i-1}C_{i-1}^*\) such that
\[
H_i\subseteq C_{i-1}^*.
\]
Finally, we define $\pi_i$ as the unique signed permutation in $S_i^B$ such that
\[
(B_{\pi_i},B_{\pi_i}^*)
=
(C_{i-1},C_{i-1}^*),
\]
with the convention that, in the only ambiguous case, namely when $|C^*_{i-1}|=i-1$, we choose 
\begin{itemize}
    \item $\pi_i\1(i)=1$, if $\sigma^{-1}(i)>0$ and $\tau^{-1}(i)>0$,
    \item $\pi_i\1(i)=-1$, otherwise. 
\end{itemize} 
\end{algorithm}

\begin{remark}[$B$-Insertion]\label{rem:insertionB}
Observe that $\r_{\pi_i}=\pi_{i-1}$. Moreover, the complete notation of $\pi_i$ in Step 2 can be written explicitly as follows:               
    \begin{equation}\label{eq:insertionB}
            \pi_i=\begin{cases}
                C'_{i-1}\o{i}C''_{i-1}iC^*_{i-1},&\emph{if }|C^*_{i-1}|\leq i-2,\\
                C_{i-1}\o{i}iC_{i-1}^*,&\emph{if }|C^*_{i-1}|=i-1\emph{ and } \sigma^{-1}(i)>0
    , \tau^{-1}(i)>0,\\
                C_{i-1}i\o{i}C_{i-1}^*,&\emph{if }|C^*_{i-1}|=i-1\emph{ and at least one of } \sigma^{-1}(i), \ \tau^{-1}(i) \ \emph{is negative,}\\
                C_{i-1}iC_{i-1}^{*'}\o{i}C^{*''}_{i-1},\ &\emph{if }|C^*_{i-1}|\geq i,
            \end{cases}
        \end{equation}
        where 
        $$C_{i-1}=C'_{i-1}C''_{i-1} \text{ with } |C_{i-1}'|=|C_{i-1}^*|,$$
        and  
        $$C_{i-1}^*=C_{i-1}^{*'}C^{*''}_{i-1}\text{ with }|C_{i-1}^{*''}|=|C_{i-1}|.$$
\end{remark}

\begin{example} 
    Let $\s=435\o{1}\o{2}, \q=\o{2}135\o{4}\in S^B_5$. We apply Algorithm~\ref{alg:algoB} with $\s$ and $\q$ as input:
    \begin{itemize}
        \item since $\s\1(1)<0$ we set $\pi_1=1\o{1}$;
        \item $H_2=\{\o{1},1\}$, so $C_1^*=1\o{1}$ and we get $\pi_2=21\o{1}\o{2}$;
        \item $H_3=\{\o{2},\o{1}\}$, so $C_2^*=\o{1}\o{2}$ and, since we are in the ambiguous case of Step 2 and both $\s\1(3)>0$ and $\q\1(3)>0$, we get $\pi_3=21\o{3}3\o{1}\o{2}$;
        \item $H_4=\{\o{3},\o{2},\o{1},1,2,3\}$, so $C_3^*=\pi_3$ and we insert $4$ as follows: $\pi_4=421\o{3}3\o{1}\o{2}\o{4}$;
        \item $H_5=\{\o{4},\o{2},\o{1}\}$, so $C_4^*=\o{1}\o{2}\o{4}$ and we get $\pi_5=421\o{5}\o{3}35\o{1}\o{2}\o{4}$.
    \end{itemize}
    In conclusion, we obtain $J_B(\s,\q)=\pi_5=35\o{1}\o{2}\o{4}$. The computations for $i$ from $2$ to $5$ are also displayed in the following table. 
     \begin{center}
        \begin{tabular}{|c|c|c|c|c|c|}
            \hline
            & & & & &\\[-4mm]
            $i$ & $H^\s_i $ & $H^\q_i$ & $H_i=H^\s_i\cup H^\q_i$ & $C^*_{i-1}$ & $\pi_i$\\[1.5mm]
             \hline
            & & & & &\\[-4mm]
            $2$ & $\{\o{1},1\}$ &$\{1\}$ &$\{\o{1},1\}$ & $1\o{1}$ & $21\o{1}\o{2}$\\[0.5mm]
            \hline
            & & & & &\\[-4mm]
            $3$ &$\{\o{2},\o{1}\}$ & $\emptyset$ & $\{\o{2},\o{1}\}$ & $\o{1}\o{2}$  & $21\o{3}3\o{1}\o{2}$ \\[0.5mm]
            \hline
            & & & & &\\[-4mm]
            $4$ & $\{\o{1},\o{2},3\}$ & $\{\o{3},\o{2},\o{1},1,2,3\}$ & $\{\o{3},\o{2},\o{1},1,2,3\}$ & $21\o{3}3\o{1}\o{2}$  & $421\o{3}3\o{1}\o{2}\o{4}$ \\[0.5mm]
            \hline
            & & & & &\\[-4mm]
            $5$ & $\{\o{2},\o{1}\}$ & $\{\o{4}\}$ & $\{\o{4},\o{2},\o{1}\}$ & $\o{1}\o{2}\o{4}$ & $421\o{5}\o{3}35\o{1}\o{2}\o{4}$ \\[0.5mm]
            \hline
        \end{tabular}
    \end{center}
\end{example}

\medskip

The main result of this section is the following theorem, stating that Algorithm~\ref{alg:algoB} computes the join of the two input signed permutations.

\begin{theorem}\label{thm:join}
    Let $\s,\q\in S^B_n$ and consider the sequence $\pi_1,\pi_2,\ldots,\pi_n$ constructed by Algorithm~\ref{alg:algoB} with $\s$ and $\q$ as input. Then, for every $i\in[n]$,
        $$\pi_i=\r_\s^{n-i}\jb\r_\q^{n-i}.$$
In particular,
        $$J_B(\s,\q)=\s\jb\q.$$
\end{theorem}

\begin{proof}
    We prove by induction on $i\in[n]$ that $\pi_i=\r_\s^{n-i}\jb\r_\q^{n-i}\in S^B_i$. 
    The base case $i=1$ is trivial by Step 1 of Algorithm~\ref{alg:algoB}: $\pi_1=\r_\s^{n-1}\jb\r_\q^{n-1}\in S^B_1$.
    Now assume $i>1$, so that, by the inductive hypothesis, $\pi_{i-1}=\r_\s^{n-i+1}\jb\r_\q^{n-i+1}$. 
    First we prove that $\pi_i$ is an upper bound for $\r_\s^{n-i}$ and $\r_\q^{n-i}$, namely that $\r_\s^{n-i},\r_\q^{n-i}\wB\pi_i$; we prove this only for $\s$, the case of $\q$ being analogous. 
    We verify the following inclusions: 
    \begin{equation*}
        \Inv((\r_\s^{n-i})\1)\subseteq\Inv(\pi_i\1),\quad
        \Neg((\r_\s^{n-i})\1)\subseteq\Neg(\pi_i\1),\quad
        \Nsp((\r_\s^{n-i})\1)\subseteq\Nsp(\pi_i\1).
    \end{equation*}
    We recall that, since $\r_{\pi_i}=\pi_{i-1}$, the inductive hypothesis and Lemma~\ref{lem:n_cut_Inv_Neg_Nsp} imply that the above inclusions hold for all elements not involving $i$; namely,
     \begin{equation}
        \begin{array}{c}
        \Inv((\r_\s^{n-i+1})\1)\subseteq\Inv(\pi_{i-1}\1)\subseteq\Inv(\pi_i\1),\\
        \Neg((\r_\s^{n-i+1})\1)\subseteq\Neg(\pi_{i-1}\1)\subseteq\Neg(\pi_i\1),\\
        \Nsp((\r_\s^{n-i+1})\1)\subseteq\Nsp(\pi_{i-1}\1)\subseteq\Nsp(\pi_i\1).
        \end{array}
    \end{equation}
    It remains to check those involving $i$. 
    
    Suppose that $(h,i)\in \Inv((\r_\s^{n-i})\1)$. Then $h\in H^\s_i$ and by Step 2 of Algorithm~\ref{alg:algoB}, we get $h\in H_i\subseteq C^*_{i-1}= B^*_{\pi_i}$ which is equivalent to saying $\pi_i\1(h)>\pi_i\1(i)$, i.e. $(h,i)\in\Inv(\pi_i\1)$.
    
    Suppose $i\in\Neg((\r_\s^{n-i})\1)$ and observe that by the definition of $B$-cut and Remark~\ref{rmk:}, $|H^\s_i|=|B^*_{\r_\s^{n-i}}|\geq i-1$.    
    Hence,  $|C^*_{i-1}|\geq|H_i|\geq i-1$ and the only possible cases are the third and the fourth of Equation~\eqref{eq:insertionB} of Remark~\ref{rem:insertionB}, thus $\pi_i\1(i)<0$, i.e. $i\in \Neg(\pi_i\1)$.
    
    Now, suppose $\{h,i\}\in\Nsp((\r_\s^{n-i})\1)$, so  $\o{h}\in H^\s_i$. Thus, we can argue as we did for inversions and obtain $\o{h}\in H_i\subseteq C^*_{i-1}= B^*_{\pi_i}$, implying $\{h,i\}\in\Nsp(\pi_i\1)$.
    
    We have thus shown that $\r_\s^{n-i},\r_\q^{n-i}\wB\pi_i$; it remains to prove that for any signed permutation $\b\in S^B_i$ such that $\r_\s^{n-i},\r_\q^{n-i}\wB\b$ we have $\pi_i\wB\b$. 
    First observe that by Proposition~\ref{prop:invarianza}, we know $\r_\s^{n-i+1},\r_\q^{n-i+1}\wB\r_\b$, thus by the inductive hypothesis and the definition of join we have $\pi_{i-1}=\r_\s^{n-i+1}\jb\r_\q^{n-i+1}\wB\r_\b$, so 
    \begin{equation*}
        \Inv(\pi_{i-1}\1)\subseteq\Inv(\r_\b\1),\quad
        \Neg(\pi_{i-1}\1)\subseteq\Neg(\r_\b\1),\quad
        \Nsp(\pi_{i-1}\1)\subseteq\Nsp(\r_\b\1).
    \end{equation*}
    The above inclusions and Lemma~\ref{lem:n_cut_Inv_Neg_Nsp} show that, to prove $\pi_i\wB \b$ or, equivalently,
    \begin{equation*}
        \Inv(\pi_i\1)\subseteq\Inv(\b\1),\quad
        \Neg(\pi_i\1)\subseteq\Neg(\b\1),\quad
        \Nsp(\pi_i\1)\subseteq\Nsp(\b\1),
    \end{equation*}
    it suffices to consider only the elements involving $i$.
    Now, we let
    \begin{enumerate}[label=(\alph*)]
        \item $(h,i)\in \Inv(\pi_i\1)$, i.e. $h\in B^*_{\pi_i}$;
        \item $i\in\Neg(\pi_i\1)$;
        \item $\{l,i\}\in\Nsp(\pi_i\1)$, i.e. $\o{l}\in B^*_{\pi_i}$. 
    \end{enumerate} 
    
    \noindent\textbf{Case 0:} First of all, let us take care of the cases that are easier to analyze:
    \begin{enumerate}[label=(\alph*)]
        \item if $h\in H_i$ then by Remark~\ref{rmk:}, $(h,i)\in \Inv((\r_\s^{n-i})\1)\cup\Inv((\r_\q^{n-i})\1)$ and by hypothesis, $\r_\s^{n-i},\r_\q^{n-i}\wB\b$, thus $(h,i)\in\Inv(\b\1)$;
        \item if $i\in\Neg(\s\1)\cup\Neg(\q\1)$, then by Lemma~\ref{lem:n_cut_Inv_Neg_Nsp}, $i\in\Neg((\r_\s^{n-i})\1)\cup\Neg((\r_\q^{n-i})\1)$, and hence necessarily $i\in\Neg(\b\1)$;
        \item if $\o{l}\in H_i$ then by Remark~\ref{rmk:}, $\{l,i\}\in\Nsp((\r_\s^{n-i})\1)\cup\Nsp((\r_\q^{n-i})\1)$, so as above we conclude that $\{l,i\}\in\Nsp(\b\1)$.
    \end{enumerate} 
    Now we suppose that $h,\o{l}\in  B^*_{\pi_i}\setminus H_i$ and $i\notin\Neg(\s\1)\cup\Neg(\q\1)$; we consider $k$, the first entry of the string $B^*_{\pi_i}$, so by Step 2 of Algorithm~\ref{alg:algoB} we have $k\in H_i$ and $\pi_i\1(h),\pi_i\1(\o{l})>\pi_i\1(k)$. We assume without loss of generality that $k\in H^\s_i$.
    
\noindent \textbf{Case 1:} $k<0$. We observe that $\s\1(k)>\s\1(i)$, so $\{\o{k},i\}\in\Nsp(\s\1)$:
    \begin{enumerate}[label=(\alph*)]
        \item since $h\notin H^\s_i$, we get $\s\1(h)<\s\1(i)<\s\1(k)$ and we have two possibilities. 
        If $h\neq \o{k}$, then $\{h,\o{k}\}\in\Nsp(\s\1)$ and, since $h,\o{k}<i$, by Lemma~\ref{lem:n_cut_Inv_Neg_Nsp}, $\{h,\o{k}\}\in\Nsp((\r_\s^{n-i})\1)\subseteq\Nsp(\pi_i\1)$. 
        If $h=\o{k}$, then by the same argument we get $h\in\Neg(\pi_i\1)$.
        Both imply $\pi_i\1(h)<\pi_i\1(k)$ which is a contradiction as $h\in  B^*_{\pi_i}$ and $k$ is the first entry of $B^*_{\pi_i}$;

        \item we may also assume $\pi_i\1(i)\neq\o{1}$, since otherwise we are in case 3 of Equation~\eqref{eq:insertionB} of Remark~\ref{rem:insertionB} so $i\in\Neg(\s\1)\cup\Neg(\q\1)$ as in Case 0(b); so $\pi_i\1(i)<\o{1}$ and $k\in H^\s_i$ implies $\s\1(k)>\s\1(i)>0$, so $\o{k}\in\Neg((\r_\s^{n-i})\1)\subseteq\Neg(\pi_i\1)$ which is absurd since $\pi_i\1(k)=\pi_i\1(i)+1<0$, implying $\pi_i\1(\o{k})>0$;
        \item the assumption $\o{l}\in  B^*_{\pi_i}\setminus H_i$ gives $\pi_i\1(l)<\pi_i\1(\o{k})$ and $k\in H^\s_i$ implies $\s\1(k)>\s\1(i)$, which yields the negative sum pair $\{\o{k},i\}\in\Nsp((\r_\s^{n-i})\1)\subseteq\Nsp(\b\1)$; from which we discuss two subcases:
    \begin{itemize}
        \item[(c1)] if $0<\o{k}<l$, then $(\o{k},l)\in\Inv(\pi_i\1)$ which by Lemma~\ref{lem:n_cut_Inv_Neg_Nsp} and the inductive hypothesis implies $(\o{k},l)\in\Inv(\pi_{i-1}\1)\subseteq\Inv(\b\1)$, so
        $$0>\b\1(\o{k})+\b\1(i)>\b\1(l)+\b\1(i),$$
        i.e. $\{l,i\}\in\Nsp(\b\1)$;
        \item[(c2)] if $0<l<\o{k}$, then since $\o{l}\notin H^\s_i$, we have $\s\1(\o{l})<\s\1(k)$, which implies $(l,\o{k})\in\Inv((\r_\s^{n-i})\1)\subseteq\Inv(\pi_i\1)$. This is a contradiction since by assumption $\o{l}\in  B^*_{\pi_i}$, which yields $\pi_i\1(l)<\pi_i\1(\o{k})$.
    \end{itemize}
    \end{enumerate}

    \textbf{Case 2:} $k>0$. In this case $\s\1(k)>\s\1(i)$ implies $(k,i)\in\Inv(\s\1)$:
        \begin{enumerate}[label=(\alph*)]
        \item since $h\in B^*_{\pi_i}\setminus H_i$, we know $\s\1(h)<\s\1(i)<\s\1(k)$ and we discuss two subcases:
    \begin{itemize}
        \item[(a1)] if $0<h<k$, then $(h,k)\in\Inv(\pi_i\1)$ and by Lemma~\ref{lem:n_cut_Inv_Neg_Nsp} and inductive hypothesis we get $(h,k)\in\Inv(\pi_{i-1}\1)\subseteq\Inv(\r_\b\1)\subseteq\Inv(\b\1)$, so
        $$\b\1(i)<\b\1(k)<\b\1(h),$$
        i.e. $(h,i)\in\Inv(\b\1)$;
        \item[(a2)] if $0<k<h$, we have $(k,h)\in\Inv((\r_\s^{n-i})\1)\subseteq\Inv(\pi_i\1)$ which is a contradiction as $h\in  B^*_{\pi_i}$ and $k$ is the first entry of $B^*_{\pi_i}$;
    \end{itemize}
        \item we have $(k,i)\in \Inv((\r_\s^{n-i})\1)\subseteq\Inv(\b\1)$; moreover, by construction of $\pi_i$, we know that $\pi_i\1(k)=\pi_i\1(i)+1<0$, so by Lemma~\ref{lem:n_cut_Inv_Neg_Nsp} we get $k\in \Neg(\pi_{i-1}\1)\subseteq\Neg(\r_\b\1)\subseteq\Neg(\b\1)$. Therefore, $0>\b\1(k)>\b\1(i)$, implying $i\in\Neg(\b\1)$;
        \item again, we know $(k,i)\in\Inv((\r_\s^{n-i})\1)\subseteq\Inv(\b\1)$; moreover, since $\o{l}\in B^*_{\pi_i}$, we have $\pi_i\1(\o{l})>\pi_i\1(k)$ and we distinguish two possibilities.
        If $l\neq k$, then $\{l,k\}\in \Nsp(\pi_i\1)$ and by Lemma~\ref{lem:n_cut_Inv_Neg_Nsp} we get $\{l,k\}\in\Nsp(\pi_{i-1}\1)\subseteq\Nsp(\r_\b\1)\subseteq\Nsp(\b\1)$.
        If $l=k$, then $l\in \Neg(\pi_i\1)$ and by analogous arguments $l\in\Neg(\b\1)$.
        In both cases we get 
        $$\b\1(l)+\b\1(i)<\b\1(l)+\b\1(k)<0,$$ 
        so $\{l,i\}\in \Nsp(\b\1)$.
    \end{enumerate}
    We showed that $\pi_i\wB\b$ for any $\b\in S^B_i$ such that $\r_\s^{n-i},\r_\q^{n-i}\wB\b$. Therefore, we proved by induction that $\pi_i=\r_\s^{n-i}\jb\r_\q^{n-i}$ for any $i\in[n]$. This concludes the proof.
\end{proof}
The result just proven guarantees that Algorithm~\ref{alg:algoB} provides a way to compute the join of two signed permutations in the poset $(S^B_n,\wB)$.

\begin{figure}[h]
    \centering
    \includegraphics[scale=0.7]{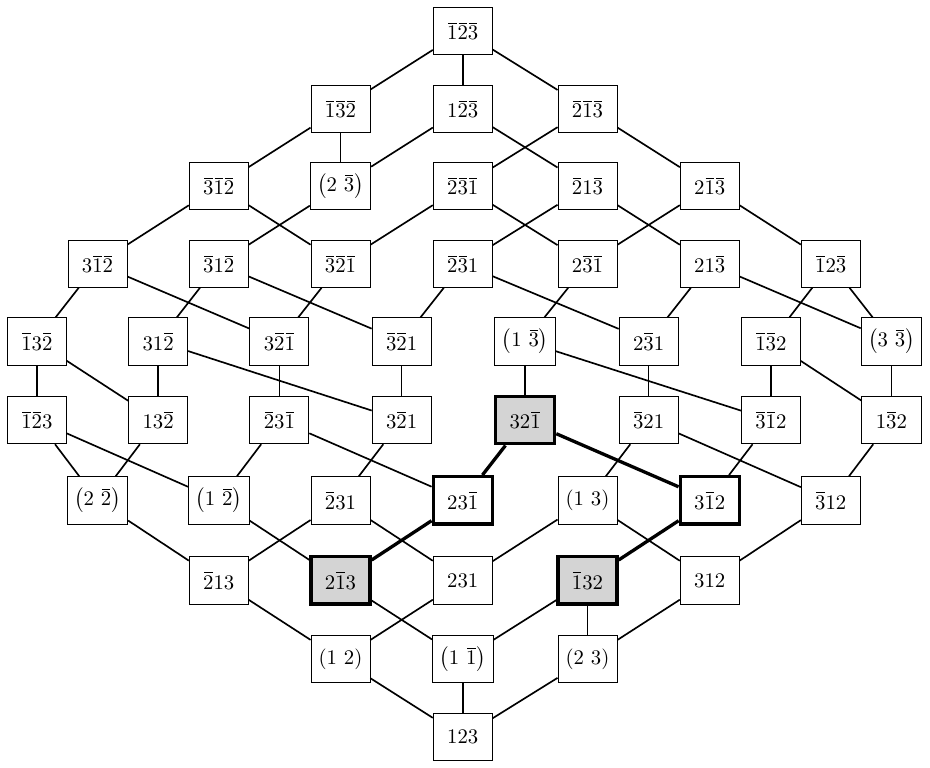}
    \caption{The weak order on $S^B_3$. Reflections are denoted by transpositions and all remaining elements by their window notation. The highlighted vertices represent the signed permutations $2\bar{1}3$, $\bar{1}32$, and their join $32\bar{1}$. }
    \label{fig:Hasse}
\end{figure}


\subsection{Type $D$}


\begin{definition}[$D$-cut]\label{def:Dcut}
    The {\em D-cut} of $\sigma\in S^D_n$ is the pair of strings $(D_\sigma,D_\sigma^*)$ defined as follows. Let $k:=|\s\1(n)|$. Then:
    \begin{enumerate}[label=(\roman*)]
        \item if $\s\1(n)<-2$, then
         \begin{equation*}
        \begin{split}
            &D_\s=\s(\o{n})\s(\o{n-1})\c\s(\o{k+1})=B_{\s(1\o{1})},\\
            &D_\s^*=\s(\o{k-1})\c\s(\o{2})\s(1)\s(\o{1})\s(2)\c\s(k-1)\s(k+1)\c\s(n)=B_{\s(1\o{1})}^*;
            \end{split}
        \end{equation*}
        \item if $\s\1(n)=-2$, then
         \begin{equation*}
        \begin{split}
            &D_\s=\s(\o{n})\s(\o{n-1})\c\s(\o{3})=B_{\s(1\o{1})},\\
            &D_\s^*=\s(1)\s(\o{1})\s(3)\c\s(n)=B_{\s(1\o{1})}^*;
            \end{split}
        \end{equation*}
        \item if $\s\1(n)=-1$, then
         \begin{equation*}
        \begin{split}
            &D_\s=\s(\o{n})\s(\o{n-1})\c\s(\o{3})=B_{\s(12)(1\o{1})},\\
            &D_\s^*=\s(2)\s(\o{2})\s(3)\c\s(n)=B_{\s(12)(1\o{1})}^*;
            \end{split}
        \end{equation*}
        \item if $\s\1(n)>0$, then
        \begin{equation*}
        \begin{split}              
            &D_\s=\s(\o{n})\s(\o{n-1})\c\s(\o{k+1})\s(\o{k-1})\c\s(\o{1})\s(1)\c\s(k-1)=B_\s,\\
            &D_\s^*=\s(k+1)\c\s(n)=B_\s^*.
            \end{split}
            \end{equation*}
    \end{enumerate}
\end{definition}

In the above definition, we have highlighted the relation between the $D$-cut and the $B$-cut in each case.
The $D$-cut gives rise to a map $\y:S^D_n\rightarrow S^D_{n-1}$, where $\y(\s):=D_\s D^*_\s\in S^D_{n-1}.$ 
For brevity, we write $\y_\s$ instead of $\y(\s)$. 
Unlike in type $B$, when $\s\1(n)<0$ the two central entries in the complete notation of $\s$ need to be swapped. 
This modification guarantees that $\y_\s$ is an even signed permutation, and not merely a signed permutation. The four cases of Definition~\ref{def:Dcut}, together with the corresponding value of $\y$, are illustrated in the following example.

\begin{example}
Consider 
\[
\mu=1\o{3}2\o{4},\qquad
\tau=2\o{4}1\o{3},\qquad
\s=\o{4}2\o{3}1,\qquad
\nu=2\o{1}4\o{3},
\]
in $S_4^D$, for which
$
\mu^{-1}(4)=-4,\quad
\tau^{-1}(4)=-2,\quad
\sigma^{-1}(4)=-1,\quad
\nu^{-1}(4)=3.
$ Their $D$-cuts are, respectively,
\begin{align*}
\dncut{\mu}&=(\emptyset,\o{2}31\o{1}\o{3}2) \quad \dncut{\tau}=(3\o{1},2\o{2}1\o{3}) \\
\dncut{\s}&=(\o{1}3,2\o{2}\o{3}1) \ \, \quad \dncut{\nu}=(3\o{1}\o{2}2\o{1},\o{3}). 
\end{align*}
Moreover, $\y_\mu=\o{1}\o{3}2, \y_\tau=\o{2}1\o{3}, \y_\s=\o{2}\o{3}1,  \text{and} \ \y_\nu=2\o{1}\o{3}$ all in $S_3^D$.
\end{example}

\begin{remark}
Like the $B$-cut, the $D$-cut uniquely determines an even signed permutation $\s\in S^D_n$, unless $|D^*_\s|=n$, i.e., $\s\1(n)\in\{-1,-2\}$. For example, $\s=\o{2}1\o{3}\o{4}5\o{5}43\o{1}2$ has the same $D$-cut as $\q=\o{2}1\o{3}5\o{4}4\o{5}3\o{1}2$, as $\dncut{\s}=\dncut{\tau}=(\o{2}1\o{3},4\o{4}\o{5}3\o{1}2)$.
\end{remark}

\begin{remark}
For every $\sigma\in S_n^D$, we have
    \begin{equation}
        \y_\s=\begin{cases}
            \r_{\s(1 \o{1})},  &\emph{ if }\s\1(n)\leq -2, \\
            \r_{\s(1 2)(1 \o{1})}, &\emph{ if }\s\1(n)=-1,\\
            \r_\s, &\emph{otherwise}.
        \end{cases}
    \end{equation}
\end{remark}

\begin{lemma}\label{lem:D_cut_Inv_Nsp}
Let $\s\in S^D_n$. Then
    \begin{align*}
        \Inv(\y_\s\1)&=\Inv(\s\1)\setminus\{(k,n)\mid k\in[n-1]\};\\
        \Nsp(\y_\s\1)&=\Nsp(\s\1)\setminus\{\{k,n\}\mid k\in[n-1]\}.
    \end{align*}
\end{lemma}

\begin{proof}
The complete notation of $\y_\s$ is obtained from that of $\s$ by deleting the entries $n$ and $\o n$. Apart from a possible exchange of two middle entries having the same absolute value, the relative order of all remaining entries is preserved. Since inversions and negative sum pairs involve entries with distinct absolute values, this exchange does not affect either statistic. It follows from items~\ref{it:inv} and~\ref{it:nsp} in the proof of Lemma~\ref{lem:n_cut_Inv_Neg_Nsp}, that all inversions and negative sum pairs not involving $n$ are preserved, whereas precisely those involving $n$ are removed. This proves the result.
\end{proof}

\begin{proposition}
    Let $\s,\q\in S^D_n$ and suppose that $\s\wD\q$. Then
    \begin{enumerate}[label=(\roman*)]
        \item $D^*_\s\subseteq D^*_\q$;
        \item the map $\y$ is order-preserving, that is, $\y_\s\wD\y_\q$.
    \end{enumerate}
\end{proposition}
The proof is analogous to that of Proposition~\ref{prop:invarianza} and is omitted.

\begin{remark}\label{rmk:2}
    Observe that, in general, $H_i^\s$ does not coincide with the underlying set of the string $D^*_{\y_\s^{n-i}}$. However, by Lemma~\ref{lem:D_cut_Inv_Nsp} we have that
    \begin{enumerate}[label=(\roman*)]
        \item $(h,i)\in \Inv((\y_\s^{n-i})\1)$ if and only if $h\in H^\s_i$; 
        \item $\{h,i\}\in\Nsp((\y_\s^{n-i})\1)$ if and only if $\o{h}\in H^\s_i$.
    \end{enumerate}
\end{remark}

\begin{algorithm}\label{alg:algoD}
Given $\s,\q\in S^D_n$, we recursively construct a sequence 
$$\th_1,\th_2,\ldots,\th_n,$$
where $\th_i\in S^D_i$. We denote by $J_D(\sigma,\tau)=\th_n$ the final output of the algorithm.
\smallskip

\noindent \textbf{Step 1: Initialization.} Set $\th_1=\o{1}1.$ 
\smallskip
    
\noindent \textbf{Step 2: Recursive construction.} For $i=2,3,\ldots,n$, assume that \(\th_{i-1}\in S_{i-1}^D\) has already been constructed. Let
\[
H_i:=H_i^\sigma\cup H_i^\tau.
\]
We define \(E_{i-1}^*\) to be the shortest suffix of \(\th_{i-1}=E_{i-1}E_{i-1}^*\) such that
\[
H_i\subseteq E_{i-1}^*.
\]
Finally, we define $\th_i$ as the unique even signed permutation in $S_i^D$ such that  
\[
(D_{\th_i},D_{\th_i}^*)
=
(E_{i-1},E_{i-1}^*),
\]
with the convention that, in the only ambiguous case, namely when $|E^*_{i-1}|=i$, we choose 
\begin{itemize}
    \item $\th_i\1(i)=-1$, if $\th_{i-1}(1)\notin H_i$,
    \item $\th_i\1(i)=-2$, otherwise. 
\end{itemize}
\end{algorithm}

\begin{remark}[$D$-Insertion]
Observe that $\y_{\th_i}=\th_{i-1}$. Moreover, the complete notation of $\th_i$ in Step 2 can be written explicitly as follows: 
        \begin{equation}\label{eq:D_insertion}
            \th_i=\begin{cases}
                E'_{i-1}\o{i}E''_{i-1}iE^*_{i-1},&\emph{if }|E^*_{i-1}|\leq i-2,\\
                E_{i-1}\o{i}iE_{i-1}^*,&\emph{if }|E^*_{i-1}|=i-1,\\
                \th_{i-1}(\o{i-1})\c\th_{i-1}(1)i\o{i}\th_{i-1}(\o{1})\c\th_{i-1}(i-1),  &\emph{if }|E^*_{i-1}|=i\emph{ and } \th_{i-1}(1)\notin H_i,\\
                \th_{i-1}(\o{i-1})\c i\th_{i-1}(1)\th_{i-1}(\o{1})\o{i}\c\th_{i-1}(i-1),     &\emph{if }|E^*_{i-1}|=i\emph{ and } \th_{i-1}(1)\in H_i,\\
                E_{i-1}i\c\th_{i-1}(1)\th_{i-1}(\o{1})\c\o{i}E^{*''}_{i-1},\ &\emph{if }|E^*_{i-1}|> i,
            \end{cases}
        \end{equation}
        where 
        $$E_{i-1}=E'_{i-1}E''_{i-1} \quad \text{with} \quad |E_{i-1}'|=|E_{i-1}^*|,$$
        and  
         $E^{*''}_{i-1}$ is the suffix of $E_{i-1}^*$ such that $$|E_{i-1}^{*''}|=|E_{i-1}|.$$
\end{remark}

\begin{theorem}\label{thm:joinD}
       Let $\s,\q\in S^D_n$ and consider the sequence $\th_1,\th_2,\ldots,\th_n$ constructed by Algorithm~\ref{alg:algoD} with $\s$ and $\q$ as input. Then, for every $i\in[n]$,
       $$\th_i=\y_\s^{n-i}\jd\y_\q^{n-i}\in S^D_i.$$
       In particular,
       $$J_D(\s,\tau)=\s\jd\q.$$    
\end{theorem}

\begin{proof}
    The proof closely follows that of Theorem~\ref{thm:join}, except that we only need to deal with inversions and negative sum pairs. 
    We follow an analogous induction on $i\in[n]$ to prove that $\th_i=\y_\s^{n-i}\jd\y_\q^{n-i}\in S^D_i$.

    First, we prove that $\th_i\geq_D\y_\s^{n-i}\jd\y_\q^{n-i}$ observing that all arguments work as in type $B$, except in the third and fourth cases of Equation~\eqref{eq:D_insertion}, which we analyze separately. Thus, we assume $|E^*_{i-1}|=i$ and either
    \begin{equation}\label{eq:D_case3}
        \th_i=\th_{i-1}(\o{i-1})\c\th_{i-1}(1)i\o{i}\th_{i-1}(\o{1})\c\th_{i-1}(i-1), \emph{ with }\th_{i-1}(1)\notin H_i
    \end{equation}
    or 
    \begin{equation}\label{eq:D_case4}
        \th_i=\th_{i-1}(\o{i-1})\c i\th_{i-1}(1)\th_{i-1}(\o{1})\o{i}\c\th_{i-1}(i-1), \emph{ with } \th_{i-1}(1)\in H_i.\\
    \end{equation}
    We observe that, from the definition of $D$-cut, in both \eqref{eq:D_case3} and \eqref{eq:D_case4}, we have 
    $$D^*_{\th_i}=\th_{i-1}(\o{1})\th_{i-1}(1)\c\th_{i-1}(i-1).$$
    Therefore, the main difference is that if $k$ denotes the first entry of $D^*_{\th_i}$, then in the complete notation of $\th_i$ the entries $i$ and $k$ do not necessarily lie on the left of all the entries of $D^*_{\th_i}$. 
    From now on, until we say otherwise, we set $\th_{i}$ one of these two cases.
    We verify the following inclusions
    \begin{equation*}
        \Inv((\y_\s^{n-i})\1)\subseteq\Inv(\th_i\1),\qquad
        \Nsp((\y_\s^{n-i})\1)\subseteq\Nsp(\th_i\1),
    \end{equation*}
    for the elements involving $i$, since for the others the result follows from $\y_{\th_i}=\th_{i-1}$, the inductive hypothesis and Lemma~\ref{lem:D_cut_Inv_Nsp}.
    
    So, suppose $(h,i)\in \Inv((\y_\s^{n-i})\1)$.
    By Remark~\ref{rmk:2} we know that $h\in H^\s_i$ and by Step 2 of Algorithm~\ref{alg:algoD}, we get $h\in H_i\subseteq E^*_{i-1}= D^*_{\th_i}$.
    In \eqref{eq:D_case4} we always have $\th_i\1(h)>\th_i\1(i)$, so $(h,i)\in\Inv(\th_i\1)$.
    In \eqref{eq:D_case3} we have the same situation unless $h=\th_{i-1}(1)\notin H_i$, but this cannot happen because $h\in H^\s_i$.
    
    Now, suppose $\{h,i\}\in\Nsp((\y_\s^{n-i})\1)$, so by Remark~\ref{rmk:2}, $\o{h}\in H^\s_i\subseteq H_i\subseteq E^*_{i-1}= D^*_{\th_i}$. Thus, we can argue as we did for inversions and obtain $\th_i\1(\o{h})>\th_i\1(i)$, so $\{h,i\}\in\Nsp(\th_i\1)$.
    
    Now, we need to prove that $\th_i\wD \y^{n-i}_\s\jd\y_\q^{n-i}$, which is done by showing
    \begin{equation*}
         \Inv(\th_i\1)\subseteq\Inv(\b\1),\qquad        \Nsp(\th_i\1)\subseteq\Nsp(\b\1),
    \end{equation*}
    for any $\b\in S^D_i$ such that $\y^{n-i}_\s,\y_\q^{n-i}\wD\b$.

    Again, we only need to deal with elements involving $i$. So, we consider:
    \begin{enumerate}[label=(\alph*)]
        \item $(h,i)\in \Inv(\th_i\1)$, implying $h\in D^*_{\th_i}$;
        \item $\{l,i\}\in\Nsp(\th_i\1)$, implying $\o{l}\in D^*_{\th_i}$. 
    \end{enumerate} 
    
    Case 0 is completely analogous to that in the proof of Theorem~\ref{thm:join}.
    
    Now we suppose that $h,\o{l}\in  D^*_{\th_i}\setminus H_i$ and let $k$ be the first entry of $D^*_{\th_i}$. 
    By Step 2 of Algorithm~\ref{alg:algoD} we have $k\in H_i$ and $\th_i\1(h),\th_i\1(\o{l})>\th_i\1(k)$, even when we are in cases \eqref{eq:D_case3} or \eqref{eq:D_case4}, because if $k=\th_{i-1}(\o{1})$ and $\th_{i-1}(1)\in\{h,\o{l}\}$ we obtain a contradiction.
   
    The other parts of the proof are completely analogous to the corresponding parts of the proof of Theorem~\ref{thm:join}, except for a particular situation in the fifth case of \eqref{eq:D_insertion}, namely when $|E^*_{i-1}|> i$, which we now discuss.

    \noindent \textbf{Case 1:} $k<0$, so, naturally, $h\neq k$:
    \begin{enumerate}[label=(\alph*)]
        \item if $h\neq \o{k}$, we get a contradiction by the same argument as in type $B$. The difference arises when we consider the case $h=\o{k}$, which, unlike in type $B$, does not yield a contradiction. The complete notation of $\th_i$ looks like
        \begin{equation}\label{eq:D_case5}
            \th_i=\c ik\c \th_{i-1}(1)\th_{i-1}(\o{1})\c h\o{i}\c.
        \end{equation}
        To address this case, let $q=|\th_{i-1}(1)|=|\th_{i-1}(\o{1})|$; we distinguish two cases. 
        If $q<h$, then, since $\o{h}\in H_i$ but $h\notin H_i$, we have $\s\1(h)<0$ and this implies $|H_h^\s|\geq h-1$. 
        So, either $q$ or $\o{q}$ must be in $H_h^\s\subseteq H_h$.
        This means that the algorithm would insert $q$ on the right of $h$, but in the complete notation \eqref{eq:D_case5} we see this is not the case.
        Therefore, the only possible case is $h<q$ and from \eqref{eq:D_case5} we see that $(h,q)\in \Inv(\th_i\1)$ and since this inversion does not involve $i$, we also know $(h,q)\in \Inv(\b\1)$.
        Now, it is sufficient to observe that $k$ is on the left of $q$ in \eqref{eq:D_case5}, which means $\o{h}\in H_i\setminus H_q$ and without loss of generality we can assume $\s\1(i)<\s\1(\o{h})<\s\1(q)$.
        Thus, we get $(q,i)\in\Inv(\s\1)$ implying $(q,i)\in\Inv(\b\1)$. 
        Since $(h,q),(q,i)\in\Inv(\b\1)$ we conclude that $(h,i)\in\Inv(\b\1)$;
        
        \item follows exactly as in the proof of Theorem~\ref{thm:join}.
    \end{enumerate}

    \noindent \textbf{Case 2:} $k>0$, so $k\neq \o{l}$:
    \begin{enumerate}[label=(\alph*)]
        \item follows exactly as in the proof of Theorem~\ref{thm:join};
        
        \item if $\o{l}\neq\o{k}$, with the same argument we used in the proof of Theorem~\ref{thm:join}, we get $\{l,i\}\in \Nsp(\b\1)$. 
        Assume $\o{l}=\o{k}$ and consider $q$ as we did for Case 1(a). 
        This time we see that $q<l$ and $l<q$ are both possible.
        First of all, we write the complete notation of $\th_i$:
        \begin{equation}\label{eq:D_case5_nsp}
            \th_i=\c ik\c \th_{i-1}(1)\th_{i-1}(\o{1})\c \o{l}\o{i}\c.
        \end{equation}
        We observe that $\th_i\1(q)<\th_i\1(\o{l})$, so we find a negative sum pair of $\th_i\1$ not involving $i$, and thus we know $\{l,q\}\in\Nsp(\b\1)$.
        We claim that $(q,i)\in\Inv(\b\1)$; this concludes the proof, since it implies $\{l,i\}\in\Nsp(\b\1)$.
        If $l<q$, from \eqref{eq:D_case5_nsp} we see $l\in H_i\setminus H_q$, so without loss of generality we can assume $\s\1(i)<\s\1(l)<\s\1(q)$, getting $(q,i)\in\Inv(\s\1)$, hence $(q,i)\in\Inv(\b\1)$.
        If $q<l$, from \eqref{eq:D_case5_nsp} we see $(q,l)$ is an inversion of $\th_i\1$ that does not involve $i$, so we know $(q,l)\in\Inv(\b\1)$. 
        Moreover, since $l\in H_i$, we know $(l,i)\in\Inv(\s\1)\cup\Inv(\q\1)$ and therefore $(l,i)\in \Inv(\b\1)$.
        We obtain $(q,i)\in\Inv(\b\1)$, which proves the claim.
    \end{enumerate}

    Since $\th_i\wD\b$, the induction is complete, and we conclude that $\th_i=\y_\s^{n-i}\jd\y_\q^{n-i}$ for any $i\in[n]$. 
    
\end{proof}

\begin{figure}[h]
    \centering
    \includegraphics[scale=0.7]{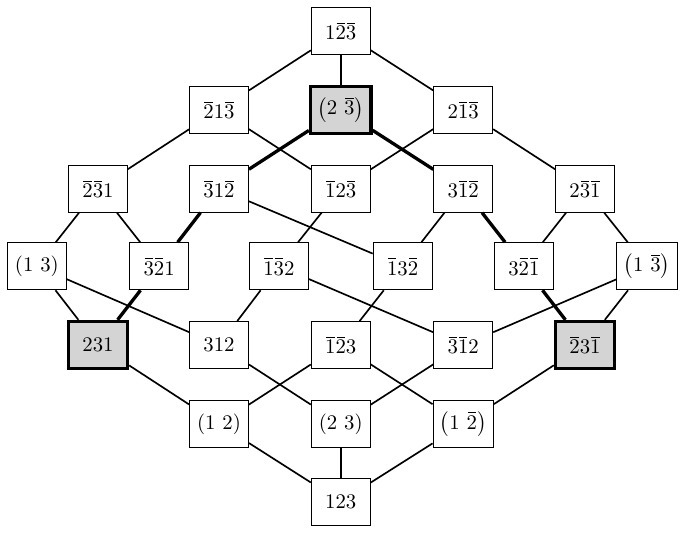}
    \caption{The weak order on $S^D_3$. Reflections are denoted by transpositions and all remaining elements by their window notation. The highlighted vertices represent the even signed permutations $231$, $\o{2}3\o{1}$, and their join $1\o{3}\o{2}$.}
    \label{fig:HasseD}
\end{figure}

\subsection{Meet}
In this short subsection, we observe how Algorithms~\ref{alg:algoB}~and~\ref{alg:algoD} can also compute the meet of two elements of $S^B_n$ and $S^D_n$, respectively.
Let $W$ be a finite Coxeter group and $w_0$ be its longest element.
It is well known that the maps $w\mapsto w_0w$ and $w\mapsto ww_0$ are order-reversing automorphisms of $(W,\w)$ (see \cite[Proposition 3.1.5]{bjorner2005combinatorics}).
We observe the following for the join and meet operations: for $u,v\in W$, we have $w_0(u\wedge_R v)= w_0u\jo w_0v.$
Indeed, by definition, $u,v\geq_R u\wedge_R v$, which by the order-reversing automorphism is equivalent to $w_0u,w_0v\w w_0(u\wedge_R v)$.
Moreover, if $w\in W$ is such that $w_0u, w_0v \w w$, then we have $u,v\geq_R w_0w$, and by the definition of meet, we get $u \wedge_R v\geq_R w_0w$.
Multiplying again by $w_0$ on the left and recalling that $w_0\1=w_0$, we obtain $w_0(u \wedge_R v)\w w$; thus, $w_0u\jo w_0v= w_0(u \wedge_R v)$.

Now, if we go back to the Coxeter system $(S^B_n, S_B)$, we see that its longest element is $w_{0,B}=\o{1}\o{2}\c\o{n}$, so multiplying a signed permutation $\s$ on the left by $w_{0,B}$ simply changes the sign of every entry in its window notation.
Therefore, given two signed permutations $\s,\q\in S^B_n$, we can compute their meet by applying Algorithm~\ref{alg:algoB} to $w_{0,B}\s=\o{\s(1)}\o{\s(2)}\c\o{\s(n)}$ and $w_{0,B}\q=\o{\q(1)}\o{\q(2)}\c\o{\q(n)}$ and then applying $w_{0,B}$ to the output $J_B(w_{0,B}\s,w_{0,B}\q)$.
In other words, we change the sign of all entries of $\s$ and $\q$, we apply the algorithm to compute the join, and then we change back the sign of all entries of the join.

In the case of the Coxeter system $(S^D_n,S_D)$, there are two situations, depending on the parity of $n$.
If $n$ is even, then it has the same longest element as $S^B_n$, so we can just apply the procedure replacing Algorithm~\ref{alg:algoB} with Algorithm~\ref{alg:algoD}.
If $n$ is odd, $w_{0,B}$ is not an even signed permutation, and in fact the longest element of $S^D_n$ is $w_{0,D}=1\o{2}\o{3}\c\o{n}$.
So, to compute the meet of two even signed permutations $\s,\q\in S^D_n$, we need to change the sign of all entries that are not $\pm 1$, then apply Algorithm~\ref{alg:algoD} to compute the join, and finally change back the sign of all entries except $\pm 1$.

\section{Characterization through permutation statistics}\label{sec_stat}

In this section we present a combinatorial characterization of the left-reflection set of the join of two signed permutations in $(S^B_n,\wB)$ and in $(S^D_n,\wD)$. Thanks to Equations~\eqref{eq:left_ref_B} and~\eqref{eq:left_ref_D}, we obtain a combinatorial description of the left-reflection set of the join in terms of the three fundamental statistics: inversions, negative entries, and negative sum pairs. We will see that a hierarchy exists among these three sets, leading to a natural order in which they can be determined. This structural description of the left-reflection set will play a crucial role in the proof of Dyer's conjecture given in the next section. We begin with the case of $S^B_n$ and then turn to $S^D_n$.
\smallskip

\subsection{Type $B$}\label{ssec_B}
We begin by recalling the notion of {\em transitive closure}. A subset $J\subseteq\{(i,j)\in[n]\times[n]\mid i<j\}$  is {\em transitively closed} if $(i,j),(j,k)\in J$ with $i<j<k$ imply $(i,k)\in J$. The smallest transitively closed set containing $J$ is denoted by $J^{tc}$. In what follows, we introduce several families of subsets. Unless stated otherwise, whenever a pair $\{i,j\}$ appears, it is implicitly assumed that $\{i,j\} \in \binom{[n]}{2}$. The first three families are defined as follows.

\begin{definition}\label{def:Ni}
For $\s,\q\in S_n^B$, let \begin{align*} 
N_1&=\{\{i,j\}\mid i,j\in\Neg((\s\jb\q)\1) \},\\ 
N_2&=\{\{i,j\}\mid \exists\{h,i\}\in\Nsp(\s\1)\cup\Nsp(\q\1), \ (h,j)\in\Inv((\s\jb\q)\1)\},\\ 
N_3&=\{\{i,j\}\mid \exists\{h,m\}\in\Nsp(\s\1)\cup\Nsp(\q\1), \ (h,i),(m,j)\in\Inv((\s\jb\q)\1)\}. 
\end{align*} 
\end{definition}

\begin{theorem}\label{thm:join_statistics_B}
	Let $\s,\q\in S^B_n$. Then: 
\begin{align*}
    &(i)&\Inv((\s\jb\q)\1)&= (\Inv(\s\1)\cup\Inv(\q\1) )^{tc};\\
    &(ii)&\Neg((\s\jb\q)\1)&=\Neg(\s\1)\cup\Neg(\q\1)\\
    & & &\quad \cup \{i\in[n]\mid \exists j\in \Neg(\s\1)\cup\Neg(\q\1), (j,i)\in\Inv((\s\jb\q)\1) \};\\
    &(iii)& \Nsp((\s\jb\q)\1) &= \Nsp(\s\1)\cup\Nsp(\q\1)\cup N_1\cup N_2\cup N_3.
\end{align*}    
\end{theorem}

Before proving the theorem, we illustrate its statements with a few examples.

\begin{example}\label{exp:stat} \ 
\begin{enumerate} 
\item Consider $\s=2\o{1}3$ and $\q=\o{1}32$ in $S^B_3$, highlighted in Figure~\ref{fig:Hasse}. We have 
\begin{align*} 
\Inv(\s\1)&=\emptyset, & \Inv(\q\1)&=\{(2,3)\},\\ 
\Neg(\s\1)&=\{1\}, & \Neg(\q\1)&=\{1\},\\ 
\Nsp(\s\1)&=\{\{1,2\}\}, & \Nsp(\q\1)&=\emptyset. 
\end{align*} 
Hence, $$\Inv((\s\jb\q)\1)=\{(2,3)\} \quad \text{and} \quad  \Neg((\s\jb\q)\1)=\{1\}.$$ 
Moreover, $N_1=\emptyset$, $N_2=\{\{1,3\}\}$, and $N_3 = \emptyset.$ Therefore, \\$\Nsp((\s\jb\q)\1) = \Nsp(\s\1)\cup\Nsp(\q\1)\cup N_1\cup N_2\cup N_3 = \{\{1,2\},\{1,3\}\}.$
\smallskip

\item Consider $\s=\o{1}23$ and $\q=\o{2}13$ in $S^B_3$. We have 
\begin{align*} 
\Inv(\s\1)&=\emptyset, & \Inv(\q\1)&=\{(1,2)\},\\ 
\Neg(\s\1)&=\{1\}, & \Neg(\q\1)&=\{2\},\\ 
\Nsp(\s\1)&=\emptyset, & \Nsp(\q\1)&=\emptyset. 
\end{align*} 
Hence, $\Inv((\s\jb\q)\1)=\{(1,2)\}$ and $\Neg((\s\jb\q)\1)=\{1,2\}.$ \\Moreover, $N_1=\{\{1,2\}\}$, $N_2=\emptyset$, and $N_3=\emptyset$. 
So $\Nsp((\s\jb\q)\1) =  \{\{1,2\}\}$. 
\smallskip

\item Finally, consider $\s=2\o{1}34$ and $\q=3142$ in $S^B_4$. We have \begin{align*} 
\Inv(\s\1)&=\emptyset, & \Inv(\q\1)&=\{(1,3),(2,3),(2,4)\},\\ \Neg(\s\1)&=\{1\}, & \Neg(\q\1)&=\emptyset,\\ \Nsp(\s\1)&=\{\{1,2\}\}, & \Nsp(\q\1)&=\emptyset. \end{align*} 
Hence, $\Inv((\s\jb\q)\1) = \{(1,3),(2,3),(2,4)\}$ and $\Neg((\s\jb\q)\1) = \{1,3\}.$\\ Moreover,  $N_1 = \{\{1,3\}\}$, $N_2 = \{\{1,3\},\{1,4\},\{2,3\}\}$, and $N_3 = \{\{3,4\}\}$. Therefore, $\Nsp((\s\jb\q)\1)= \{\{1,2\},\{1,3\},\{1,4\},\{2,3\},\{3,4\}\}.$ 
\end{enumerate} 
\end{example}

\begin{proof}[Proof of Theorem~\ref{thm:join_statistics_B}]
    We prove the three statements in order. First of all, we observe that any set of inversions of a signed permutation is transitively closed.
    Since $\s,\q\wB\s\jb\q$, it follows that $\Inv(\s\1)\cup\Inv(\q\1)\subseteq\Inv((\s\jb\q)\1)$ and we have the inclusion
    $$ (\Inv(\s\1)\cup\Inv(\q\1) )^{tc}\subseteq (\Inv((\s\jb\q)\1))^{tc}=\Inv((\s\jb\q)\1).$$
    Thus, it remains to prove the reverse inclusion. To this end, we show by induction on $i$ that
    $$\Inv(\pi_i\1)\subseteq (\Inv((\r^{n-i}_\s)\1)\cup\Inv((\r^{n-i}_\q)\1) )^{tc}.$$
    As in the proof of Theorem~\ref{thm:join}, the case $i=n$ yields the desired conclusion.
    Observe that the base case $i=1$ is trivial, since the inversion set of an element of $S^B_1$ is empty by definition.
    Assume $i>1$; by the inductive hypothesis and Lemma~\ref{lem:n_cut_Inv_Neg_Nsp} we get 
    $$\Inv(\pi_{i-1}\1)\subseteq(\Inv((\r_\s^{n-i+1})\1)\cup \Inv((\r^{n-i+1}_\q)\1))^{tc}\subseteq(\Inv((\r_\s^{n-i})\1)\cup \Inv((\r^{n-i}_\q)\1))^{tc}, $$
    and we only need to check the inversions of $\pi_i\1$ involving the entry $i$.
    Suppose $(h,i)\in\Inv(\pi_i\1)$. Naturally, if $(h,i)\in\Inv((\r^{n-i}_\s)\1)\cup\Inv((\r^{n-i}_\q)\1)$, then we are done, so we assume the opposite, namely $h\in B^*_{\pi_i}\setminus H_i$, and we let $k$ be the first entry of the string $B^*_{\pi_i}$.
    We proceed as in the proof of Theorem~\ref{thm:join}:
    if $k<0$, we have a contradiction; otherwise, if $k>0$, the only case that does not yield a contradiction is Case 2(a1), in which $0<h<k$ and $(h,k)\in\Inv(\pi_{i-1}\1)$. Now, by the inductive hypothesis there is a chain of inequalities $$h=p_1<p_2<\cdots<p_{r-1}=k$$
    such that $(p_l,p_{l+1})\in \Inv((\r_\s^{n-i+1})\1)\cup \Inv((\r^{n-i+1}_\q)\1)$, for any $l\in[r-2].$
    Moreover, since by Algorithm~\ref{alg:algoB}, $B^*_{\pi_i}$ is the shortest suffix of $\pi_{i-1}$ containing $H_i$, we have $k\in H_i$; thus $(k,i)\in\Inv((\r_\s^{n-i})\1)\cup \Inv((\r^{n-i}_\q)\1)$, and it is sufficient to set $p_r=i$ in order to get the chain $h=p_1<p_2<\cdots<p_r=i$ such that $(p_l,p_{l+1})\in \Inv((\r_\s^{n-i})\1)\cup \Inv((\r^{n-i}_\q)\1)$, for any $l\in[r-1]$. Hence, we showed that $(h,i)\in (\Inv((\r_\s^{n-i})\1)\cup \Inv((\r^{n-i}_\q)\1))^{tc}$ and this completes the proof of the inclusion $\Inv(\pi_i\1)\subseteq (\Inv((\r^{n-i}_\s)\1)\cup\Inv((\r^{n-i}_\q)\1) )^{tc}$. Taking $i=n$ yields $(i)$, as desired.
\smallskip

    For the second statement, as before, we begin by observing that the inclusion $\supseteq$ in $(ii)$ follows directly from the definition of the set $\Neg ((\s\jb\q)\1 )$ and the fact that $\s,\q\wB\s\jb\q$ implies $\Neg(\s\1)\cup\Neg(\q\1)\subseteq\Neg ((\s\jb\q)\1 )$.
    So, we only need to show the reverse inclusion, and again we do it by proving, by induction on $i\in[n]$, that
    \begin{align*}
      \Neg(\pi_i\1)&\subseteq\Neg((\r^{n-i}_\s)\1)\cup\Neg((\r^{n-i}_\q)\1)\\
      &\quad \cup \{h\in[i]\mid \exists j\in \Neg((\r^{n-i}_\s)\1)\cup\Neg((\r^{n-i}_\q)\1), (j,h)\in\Inv(\pi_i\1) \}.
    \end{align*}
    The base case $i=1$ yields $\Neg(\pi_1\1)=\Neg((\r^{n-1}_\s)\1)\cup\Neg((\r^{n-1}_\q)\1)$ as the group $S^B_1$ has only two elements; this verifies the desired inclusion. Arguing as in the first part of the proof, we only have to check the inclusion for the negative entry $i$. If $i\in\Neg((\r_\s^{n-i})\1)\cup\Neg((\r_\q^{n-i})\1)$ we are done; thus we suppose 
    $$i\in\Neg(\pi_i\1)\setminus(\Neg((\r_\s^{n-i})\1)\cup\Neg((\r_\q^{n-i})\1)).$$
    We are in the fourth case of Equation~\eqref{eq:insertionB} of Remark~\ref{rem:insertionB}, so $| B_{\pi_i}^*|\geq i$.
    Letting, as usual, $k$ be the first entry of $B^*_{\pi_i}$, and proceeding as in the proof of Theorem~\ref{thm:join}, we see that the only case not leading to a contradiction is Case 2(b): $k>0$.
    Therefore, we get $\pi_i\1(k)=\pi_i\1(i)+1<0$, which means that $k\in\Neg(\pi_i\1)$. 
    Now, by Lemma~\ref{lem:n_cut_Inv_Neg_Nsp} and the inductive hypothesis, we have two cases which are not necessarily mutually exclusive:
    \begin{itemize}
        \item[$(\triangle)$] $k\in\Neg((\r^{n-i+1}_\s)\1)\cup\Neg((\r^{n-i+1}_\q)\1);$
        \vspace{0.2cm}
        \item [$(\square)$]$k\in \{h\!\in\![i-1]\!\mid\! \exists j\!\in\! \Neg((\r^{n-i+1}_\s)\1)\!\cup\!\Neg((\r^{n-i+1}_\q)\1), (j,h)\!\in\!\Inv(\pi_{i-1}\1)\}.$
    \end{itemize}
    
    In case $(\triangle)$, we get $k\in\Neg((\r^{n-i}_\s)\1)\cup\Neg((\r^{n-i}_\q)\1)$ and by construction $(k,i)\in\Inv(\pi_i\1)$; thus $i\in\{h\in[i]\mid \exists j\in \Neg((\r^{n-i}_\s)\1)\cup\Neg((\r^{n-i}_\q)\1), (j,h)\in\Inv(\pi_i\1) \}$. 
    
    In case $(\square)$ we know there is $j\in\Neg((\r^{n-i}_\s)\1)\cup\Neg((\r^{n-i}_\q)\1)$ and the inversion $(j,k)\in\Inv(\pi_{i-1}\1)\subseteq\Inv(\pi_i\1)$; hence, since $(k,i)\in\Inv(\pi_i\1)$, we get $(j,i)\in \Inv(\pi_i\1)$ and finally
    $$i\in\{h\in[i]\mid \exists j\in \Neg((\r^{n-i}_\s)\1)\cup\Neg((\r^{n-i}_\q)\1), (j,h)\in\Inv(\pi_i\1) \}.$$ 
    So, the proof of the inclusion $\subseteq$ is complete and $(ii)$  follows by setting $i=n$.
\smallskip

    As in the previous two statements, the inclusion $\supseteq$ in $(iii)$ follows directly from the definition of the statistics; moreover, we prove the reverse inclusion by showing, by induction on $i\in[n]$, that
    \begin{equation*}
        \Nsp(\pi_i\1)\subseteq\Nsp((\r^{n-i}_\s)\1)\cup\Nsp((\r^{n-i}_\q)\1)\cup N_1(i)\cup N_2(i) \cup N_3(i),
    \end{equation*}
    where we set
    \begin{equation}
        \begin{split}
        &N_1(i)= \{\{l,j\}\mid l,j \in\Neg(\pi_i\1) \},\\
        &N_2(i)=\{\{l,j\}\mid \exists \{h,l\}\in \Nsp((\r^{n-i}_\s)\1)\cup\Nsp((\r^{n-i}_\q)\1), (h,j)\in\Inv(\pi_i\1)\},\\
		&N_3(i)=\{\{l,j\}\mid \exists\{h,m\}\in\Nsp((\r^{n-i}_\s)\1)\cup\Nsp((\r^{n-i}_\q)\1),(h,l),(m,j)\in\Inv(\pi_i\1) \}.
        \end{split}
    \end{equation}

    Observe that the base case $i=1$ is trivial, since any signed permutation in $S^B_1$ has no negative sum pairs. 
    We assume $i>1$ and consider only negative sum pairs involving the entry $i$. 
    Let $\{l,i\}\in\Nsp(\pi_i\1)$, or equivalently $\o{l}\in B^*_{\pi_i}$, and note that if $\o{l}\in H_i$, then $\{l,i\}\in\Nsp((\r^{n-i}_\s)\1)\cup\Nsp((\r^{n-i}_\q)\1)$, and we are done.
    We assume that $\o{l}\in  B^*_{\pi_i}\setminus H_i$ and show that $\{l,i\}$ is contained in $N_1(i)\cup N_2(i)\cup N_3(i)$.
    We again let $k$ denote the first entry of the string $B^*_{\pi_i}$ and  assume, without loss of generality, that $k\in H^\s_i$.
    Arguing as in Case 1(c) of the proof of Theorem~\ref{thm:join}, we are left with only two cases to consider: either $0<\o{k}<l$ or $k>0$.
    
    In the former case, we know that $\{\o{k},i\}\in\Nsp((\r_\s^{n-i})\1)$ (see (c)) and $(\o{k},l)\in\Inv(\pi_i\1)$ (see (c1)); therefore we obtain that $\{l,i\}\in N_2(i)$.
    
    In the latter case, $k>0$ and we know that $(k,i)\in\Inv(\pi_i\1)$. As in the proof of Theorem~\ref{thm:join} we have $\o{l}\in B^*_{\pi_i}$: if $l=k$, then $l\in \Neg(\pi_i\1)$ and $(k,i)\in \Inv(\pi_i\1)$, so $i\in \Neg(\pi_i\1)$, which implies $\{l,i\}\in N_1(i)$.
    On the other hand, if $l\neq k$, we have $\{l,k\}\in \Nsp(\pi_i\1)$ and by Lemma~\ref{lem:n_cut_Inv_Neg_Nsp} we get $\{l,k\}\in\Nsp(\pi_{i-1}\1)$. Now, we can use the inductive hypothesis to get 
    $$\{l,k\}\in\Nsp((\r^{n-i+1}_\s)\1)\cup\Nsp((\r^{n-i+1}_\q)\1)\cup 
    N_1(i-1)\cup N_2(i-1) \cup N_3(i-1).$$
    
    If $\{l,k\}\in\Nsp((\r^{n-i+1}_\s)\1)\cup\Nsp((\r^{n-i+1}_\q)\1)$, then by Lemma~\ref{lem:n_cut_Inv_Neg_Nsp} we obtain $\{l,k\}\in\Nsp((\r^{n-i}_\s)\1)\cup\Nsp((\r^{n-i}_\q)\1)$ and since $(k,i)\in\Inv(\pi_i\1)$, we conclude $\{l,i\}\in N_2(i)$.
    
    If $\{l,k\}\in N_1(i-1)$, then $l,k\in\Neg(\pi_{i-1}\1)$ which implies $l,k\in \Neg(\pi_i\1)$ and since $(k,i)\in\Inv(\pi_i\1)$, we get $0>\pi_i\1(k)>\pi_i\1(i)$; thus we conclude $l,i\in\Neg(\pi_i\1)$, namely $\{l,i\}\in N_1(i)$.
    
    If $\{l,k\}\in N_2(i-1)$, then we have two possibilities: 
    \begin{itemize}
        \item there is $\{h,l\}\in \Nsp((\r^{n-i+1}_\s)\1)\cup\Nsp((\r^{n-i+1}_\q)\1)$ such that $(h,k)\in\Inv(\pi_{i-1}\1)$ and in this case the fact that $(k,i)\in\Inv(\pi_i\1)$ implies $(h,i)\in\Inv(\pi_i\1)$, so $\{l,i\}\in N_2(i)$;
        \item there is $\{h,k\}\in \Nsp((\r^{n-i+1}_\s)\1)\cup\Nsp((\r^{n-i+1}_\q)\1)$ such that $(h,l)\in\Inv(\pi_{i-1}\1)$; since also $(k,i)\in\Inv(\pi_i\1)$, we get $\{l,i\}\in N_3(i)$.
    \end{itemize}
    
    The last case to discuss is $\{l,k\}\in N_3(i-1)$, i.e. there is $\{h,m\}\in\Nsp((\r^{n-i+1}_\s)\1)\cup\Nsp((\r^{n-i+1}_\q)\1)$ such that $(h,l),(m,k)\in\Inv(\pi_{i-1}\1)$.
    In this case $(k,i)\in\Inv(\pi_i\1)$ implies $(m,i)\in\Inv(\pi_i\1)$, so we obtain $\{l,i\}\in N_3(i)$ and the induction is complete.
    
    Taking $i=n$ we obtain $(iii)$ and the proof is complete.
\end{proof}

\subsection{Type $D$}

In this subsection we focus on even signed permutations and provide analogous results to describe $T_D(\s\jd\q)$. Naturally, we only need to describe inversions and negative sum pairs. 

\begin{theorem}\label{thm:join_statistics_D}
	Let $\s,\q\in S^D_n$. Then: 
\begin{align*}
    &(i)&\Inv((\s\jd\q)\1)&= (\Inv(\s\1)\cup\Inv(\q\1) )^{tc}; \\
    &(ii)&\Nsp((\s\jd\q)\1)&= \Nsp(\s\1)\cup\Nsp(\q\1)\cup N_2^D \cup N_3^D,
\end{align*}
where $N_2^D$ and $N_3^D$ are defined as in Definition~\ref{def:Ni}, with $\jb$ replaced by $\jd$.
\end{theorem}

\begin{proof}
    Clearly, the $\supseteq$ inclusion in $(i)$ holds.
    We only need to show the reverse inclusion, which we do by proving 
    $$\Inv(\th_i\1)\subseteq (\Inv((\y^{n-i}_\s)\1)\cup\Inv((\y^{n-i}_\q)\1) )^{tc}$$
    by induction on $i\in [n]$.
    Everything proceeds as in the proof of Theorem~\ref{thm:join_statistics_B}, and the only difference is found when $(h,i)\in\Inv(\th_i\1)$ and $h\notin H_i$.
    In this case, as in the proof of Theorem~\ref{thm:joinD}, there is one additional case that does not yield a contradiction.
    In fact, if $|E_{i-1}^*|>i$ and we consider $k$ to be the first entry of $E_{i-1}^*$, we see that the case $k<0$ with $h=\o{k}$ is not absurd, and it is not discussed in the proof of Theorem~\ref{thm:join_statistics_B}.
    Proceeding as in the proof of Theorem~\ref{thm:joinD}, we consider $q=|\th_{i-1}(1)|$ and find that $(h,q)\in\Inv(\th_i\1)$ and $(q,i)\in\Inv(\s\1)\cup\Inv(\q\1)$.
    By Lemma~\ref{lem:D_cut_Inv_Nsp} and the inductive hypothesis we get
    $$(h,q)\in(\Inv((\y_\s^{n-i+1})\1)\cup\Inv((\y_\q^{n-i+1})\1))^{tc}\quad\text{
    and}\quad(q,i)\in\Inv((\y_\s^{n-i})\1)\cup\Inv((\y_\q^{n-i})\1).$$
    Therefore, $(h,i)\in(\Inv((\y_\s^{n-i})\1)\cup\Inv((\y_\q^{n-i})\1))^{tc}$, which concludes the proof of $(i)$.
\smallskip

To prove $(ii)$, we adapt the proof in type $B$ to $S^D_n$. It is sufficient to remove the set involving the negative entries from the union. 
Now, we discuss only the differences from the proof of Theorem~\ref{thm:join_statistics_B}.

    The inclusion $\supseteq$ in $(ii)$ is easily checked using the definition.
    We show the reverse inclusion by checking, by induction on $i$, that
    \begin{equation*}
        \Nsp(\th_i\1)\subseteq\Nsp(( \y^{n-i}_\s)\1)\cup\Nsp(( \y^{n-i}_\q)\1)\cup N_2^D(i) \cup N_3^D(i),
    \end{equation*}
    where we set
    \begin{equation}
        \begin{split}
        &N_2^D(i)=\{\{l,j\}\mid \exists \{h,l\}\in \Nsp(( \y^{n-i}_\s)\1)\cup\Nsp(( \y^{n-i}_\q)\1), (h,j)\in\Inv(\th_i\1)\},\\
		&N_3^D(i)=\{\{l,j\}\mid \exists\{h,m\}\in\Nsp(( \y^{n-i}_\s)\1)\cup\Nsp(( \y^{n-i}_\q)\1),(h,l),(m,j)\in\Inv(\th_i\1) \}.
        \end{split}
    \end{equation}

    Observe that the base case $i=1$ is trivially verified as any even signed permutation in $S^D_1$ has no negative sum pairs. 
    We assume $i>1$ and as usual we consider only the case of negative sum pairs involving the entry $i$. 
    Everything follows as in the proof of Theorem~\ref{thm:join_statistics_B} except that, when $\{l,i\}\in\Nsp(\th_i\1)$ and $\o{l}\notin H_i$, in referring back to the proof of Theorem~\ref{thm:joinD}, we need to treat one case differently: $|E_{i-1}^*|>i$ with $l=k>0$ and $k$ being as always the first entry of $E_{i-1}^*$.

    Again, let $q:=|\th_{i-1}(1)|$; following the proof of Theorem~\ref{thm:joinD}, we obtain $\{l,q\}\in\Nsp(\th_i\1)$.
    By Lemma~\ref{lem:D_cut_Inv_Nsp} and the inductive hypothesis, we get
    $$\{l,q\}\in\Nsp(( \y^{n-i+1}_\s)\1)\cup\Nsp(( \y^{n-i+1}_\q)\1)\cup N_2^D(i-1) \cup N_3^D(i-1).$$
    From Equation~\eqref{eq:D_case5_nsp} we get $(q,i)\in\Inv(\th_i\1)$; so, if $\{l,q\}\in\Nsp(( \y^{n-i+1}_\s)\1)\cup\Nsp(( \y^{n-i+1}_\q)\1)$, we get $\{l,i\}\in N_2^D(i)$.
    Now, if we assume $\{l,q\}\in N_2^D(i-1)$, there are two possibilities:
    \begin{itemize}
        \item if there is $\{l,c\}\in \Nsp(( \y^{n-i+1}_\s)\1)\cup\Nsp(( \y^{n-i+1}_\q)\1)$ and $(c,q)\in\Inv(\th_{i-1}\1)$, since $(q,i)\in\Inv(\th_i\1)$, we conclude that $\{l,i\}\in N_2^D(i)$;
        \item if there is $\{q,c\}\in \Nsp(( \y^{n-i+1}_\s)\1)\cup\Nsp(( \y^{n-i+1}_\q)\1)$ and $(c,l)\in\Inv(\th_{i-1}\1)$, then $(q,i)\in\Inv(\th_i\1)$ implies $\{l,i\}\in N_3^D(i)$.
    \end{itemize}
    Finally, if $\{l,q\}\in N_3^D(i-1)$, then there is $\{a,b\}\in \Nsp(( \y^{n-i+1}_\s)\1)\cup\Nsp(( \y^{n-i+1}_\q)\1)$ such that $(a,l),(b,q)\in\Inv(\th_{i-1}\1)$. 
    Again, since $(q,i)\in\Inv(\th_i\1)$ we conclude that $\{l,i\}\in N_3^D(i)$.

\end{proof}

\section{Proof of Dyer's conjecture}\label{sec_paths}

In this section, we apply the results obtained above to prove Conjecture~\ref{conjecture} for Coxeter groups of types $B$ and $D$. 
Our approach follows that of \cite{BP_JOC}, but we make use of the following result of Dermenjian to simplify the proof.

\begin{theorem}[{\cite[Theorem 4.21]{dermenjian2025bruhatpreclosure}}]\label{thm:TL_preclosed}
    Let $(W,S)$ be a Coxeter system. Then every left-reflection set is preclosed; that is, $\overline{T_L(w)}=T_L(w)$ for all $w\in W$.
\end{theorem}

Let $u,v\in W$ and recall that $u,v\w u\jo v$ is equivalent to the inclusion $T_L(u)\cup T_L(v)\subseteq T_L(u\jo v)$. Therefore, Theorem~\ref{thm:TL_preclosed} and the properties of the preclosure yield
$$\overline{T_L(u)\cup T_L(v)}\subseteq \overline{T_L(u\jo v)}=T_L(u\jo v).$$
Thus, to prove Conjecture~\ref{conjecture} for Coxeter groups of types $B$ and $D$, it suffices to establish the reverse inclusion $T_L(u\jo v)\subseteq \overline{T_L(u)\cup T_L(v)}$. 
Using the characterizations from the previous section, we construct, for every reflection $t \in T_L(u\jo v)$, a palindromic $(u,v)$-Bruhat path reaching $t$, where a Bruhat path is called \emph{palindromic} if its sequence of edge labels is palindromic. 
More precisely, we prove the following two results.

\begin{theorem}\label{thm:D_conj_proof}
    Let $\s,\q\in S^D_n$ and $t\in T_D(\s\jd\q)$. Then there exists a palindromic $(\s,\q)$-Bruhat path reaching $t$. In particular, $T_D(\s\jd\q)\subseteq \overline{T_D(\s)\cup T_D(\q)}$.
\end{theorem}

\begin{theorem}\label{thm:conj_proof}
    Let $\s,\q\in S^B_n$ and $t\in T_B(\s\jb\q)$. Then there exists a palindromic $(\s,\q)$-Bruhat path reaching $t$. In particular, $T_B(\s\jb\q)\subseteq \overline{T_B(\s)\cup T_B(\q)}$.
\end{theorem}

Before proving these theorems, we introduce some terminology and preliminary observations that will be used throughout both subsections.

In what follows, we say that a product of reflections $t = t_m \cdots t_2 t_1$ {\em identifies} a Bruhat path if the factors appear in the exact order of the edge labels along the path. More explicitly, since in our convention edges in the Bruhat graph correspond to left multiplication, the product $t = t_m \cdots t_2 t_1$ identifies the path
$$e \xrightarrow{t_1} t_1 \xrightarrow{t_2} t_2 t_1 \xrightarrow{t_3} \cdots \xrightarrow{t_{m-1}} t_{m-1}\cdots t_1 \xrightarrow{t_m} t_m \cdots t_1 = t$$
reaching $t$. Naturally, this identification is valid if and only if the Coxeter length increases at each step.

To verify that the products we construct are indeed length-increasing, it is useful to note the following equivalences: for any $\b\in S^B_n$ and $1\leq a<b\leq n$,
\begin{align}
    \b\xrightarrow{\t{a}{b}}\t{a}{b}\b &\iff (a,b)\notin \Inv(\b\1) \iff \b\1(a)<\b\1(b), \label{eq:length_increasing_inv}\\
    \b\xrightarrow{\t{a}{\o{a}}}\t{a}{\o{a}}\b &\iff a\notin \Neg(\b\1) \iff \b\1(a)>0, \label{eq:length_increasing_neg}\\
    \b\xrightarrow{\t{a}{\o{b}}}\t{a}{\o{b}}\b &\iff \{a,b\}\notin \Nsp(\b\1) \iff \b\1(a)+\b\1(b)>0. \label{eq:length_increasing_nsp}
\end{align}
Equivalences~\eqref{eq:length_increasing_inv}--\eqref{eq:length_increasing_nsp} hold for even signed permutations as well, but note that $\t{a}{\o{a}}$ is not a reflection in $S^D_n$.

\begin{remark}\label{rmk:D_contained_in_B} 
    Given $\s,\q\in S^D_n$, Theorems~\ref{thm:join_statistics_B} and \ref{thm:join_statistics_D} yield the following identities:
    \begin{align*}
        \Inv((\s\jd\q)\1)&=\Inv((\s\jb\q)\1),\\
        \Nsp((\s\jd\q)\1)&=\Nsp((\s\jb\q)\1)\setminus\{\{i,j\}\mid i,j\in \Neg((\s\jb\q)\1)\}.
    \end{align*}
    Moreover, we can write their left-reflection sets as
    \begin{align}
        T_D(\s\jd\q)&= \{\t{a}{b}\mid (a,b)\in\Inv((\s\jd\q)\1)\}\sqcup\{\t{a}{\o{b}}\mid \{a,b\}\in\Nsp((\s\jd\q)\1) \},\\
        T_B(\s\jb\q)& = \{\t{a}{b}\mid (a,b)\in\Inv((\s\jb\q)\1)\}\sqcup\{\t{a}{\o{a}}\mid a\in \Neg((\s\jb\q)\1) \}\\
        & \quad \sqcup\{\t{a}{\o{b}}\mid \{a,b\}\in\Nsp((\s\jb\q)\1) \}.\nonumber
    \end{align}
    Consequently, we have $T_D(\s\jd\q)\subseteq T_B(\s\jb\q)$.
\end{remark}

Unlike in the previous sections, we first prove Theorem~\ref{thm:D_conj_proof} and then Theorem~\ref{thm:conj_proof}, since by Remark~\ref{rmk:D_contained_in_B} several cases arising in type $B$ follow directly from the corresponding ones in type $D$.
In both proofs, we consider a reflection $t$ in the left-reflection set of the join of the two given elements and distinguish cases according to whether $t$ is of $\Inv$-type, $\Neg$-type, or $\Nsp$-type. 
Using the characterizations from the previous section, we then construct a palindromic Bruhat path reaching $t$.
\smallskip

First, we settle the case of $\Inv$-type reflections simultaneously for both types. By Remark~\ref{rmk:D_contained_in_B}, for $\s,\q\in S^D_n$ and a reflection $t=\t{a}{b}$ of $\Inv$-type, we have $t\in T_D(\s\jd\q)$ if and only if $t\in T_B(\s\jb\q)$. Since this characterization is identical to the one in the symmetric group $S_n$, and reflections of $\Inv$-type generate the subgroup isomorphic to $S_n$ consisting of signed permutations with no negative entries (which is contained in both $S^D_n$ and $S^B_n$), the argument in \cite[Theorem 9]{BP_JOC} applies verbatim to show that there exists a palindromic $(\s,\q)$-Bruhat path reaching $t$ in both $B(S^D_n)$ and $B(S^B_n)$. Thus, we obtain the following lemma.

\begin{lemma}\label{lem:B_D_Inv_type}
    Let $\s,\q\in S^D_n$ (resp. $S^B_n$) and let $t\in T_D(\s\jd\q)$ (resp. $T_B(\s\jb\q)$) be a reflection of $\Inv$-type. Then there exists a palindromic $(\s,\q)$-Bruhat path from $e$ to $t$.
\end{lemma}

We now focus on the remaining two types of reflections. 

\subsection{Proof for type $D$}

In this subsection, let $\s,\q\in S^D_n$. By Lemma~\ref{lem:B_D_Inv_type}, to conclude the proof of Theorem~\ref{thm:D_conj_proof} it suffices to prove the following result.

\begin{lemma}\label{lem:path_nsp_D}
    Let $t=\t{a}{\o{b}}\in T_D(\s\jd\q)$ be a reflection of $\Nsp$-type.
    Then there exists a palindromic $(\s,\q)$-Bruhat path from $e$ to $t$.
\end{lemma}
\begin{proof}
    By Theorem~\ref{thm:join_statistics_D}, we distinguish three cases. 
    If $\{a,b\}\in \Nsp(\s\1)\cup\Nsp(\q\1)$, then $t=\t{a}{\o{b}}\in T_D(\s)\cup T_D(\q)$, which gives the trivial palindromic $(\s,\q)$-Bruhat path: $e\xrightarrow{t}t$.
    
    Next, suppose $\{a,b\}\in N_2^D$, i.e. there is a negative sum pair $\{h,a\}\in\Nsp(\s\1)\cup\Nsp(\q\1)$ such that $(h,b)\in\Inv((\s\jd\q)\1)$. 
    By Theorem~\ref{thm:join_statistics_D}, there exists a chain of inequalities $h=i_0<i_1<\c<i_k=b$ such that $(i_{j-1},i_j)\in\Inv(\s\1)\cup\Inv(\q\1)$ for any $j\in[k]$.
    We consider the palindromic product 
    \begin{equation}\label{eq:D_N2_path}
        \t{a}{\o{b}} = \t{a}{\o{h}}\t{h}{i_1}\c \t{i_{k-2}}{i_{k-1}}\t{i_{k-1}}{b}\t{i_{k-2}}{i_{k-1}}\c \t{h}{i_1}\t{a}{\o{h}}.
    \end{equation}
    To show that it identifies a Bruhat path via \eqref{eq:length_increasing_inv}~and~\eqref{eq:length_increasing_nsp}, we set $\b_0=\t{a}{\o{h}}$ and $\b_j=\t{i_{j-1}}{i_j}\b_{j-1}$ for any $j\in[k]$, and define $\g_k=\b_k$ and $\g_j=\t{i_{j-1}}{i_j}\g_{j+1}$, for any $j\in[k-1]$.
    We verify that the product~\eqref{eq:D_N2_path} identifies the palindromic path 
    $$e\xrightarrow{\t{a}{\o{h}}}\b_0\xrightarrow{\t{h}{i_1}}\b_1\xrightarrow{}\c\xrightarrow{}\b_k\xrightarrow{\t{i_{k-2}}{i_{k-1}}}\g_{k-1}\xrightarrow{}\c\xrightarrow{\t{h}{i_1}}\g_1\xrightarrow{\t{a}{\o{h}}}t.$$
    We assume first that $a\notin\{i_0,i_1,\ldots,i_{k-1}\}$, and check the length-increasing condition at each step: 
    \begin{itemize}
        \item for every  $j\in[k]$, $\b_{j-1}\1(i_{j-1})=\o{a}<i_j=\b_{j-1}\1(i_j)$, so~\eqref{eq:length_increasing_inv} yields $\b_{j-1}\xrightarrow{\t{i_{j-1}}{i_j}}\b_j$;
        \item for every $j\in [k-1]$, $\g_{j+1}\1(i_{j-1})=i_j<b=\g_{j+1}\1(i_j)$, so~\eqref{eq:length_increasing_inv} yields $\g_{j+1}\xrightarrow{\t{i_{j-1}}{i_j}}\g_j$;
        \item finally, $\g_1\1(a)+\g_1\1(h)=\o{h}+b>0$, so~\eqref{eq:length_increasing_nsp} yields $\g_1\xrightarrow{\t{a}{\o{h}}}t$.
    \end{itemize}
    A similar verification shows that the same holds when $a\in\{i_0,i_1,\ldots, i_{k-1}\}$, so the case $\{a,b\}\in N_2^D$ is settled.
\smallskip

    Finally, suppose $\{a,b\}\in N_3^D$, so there is $\{h,l\}\in\Nsp(\s\1)\cup\Nsp(\q\1)$ and by Theorem~\ref{thm:join_statistics_D} there are two chains of inequalities $h=i_0<i_1<\cdots<i_k=a$ and $l=j_0<j_1<\cdots<j_r=b$ such that $(i_{m-1},i_m),(j_{q-1},j_q)\in\Inv(\s\1)\cup\Inv(\q\1)$ for any $m\in[k]$ and $q\in[r]$. 
    
    Assume first that $\{i_0,i_1,\ldots,i_k\}\cap\{j_0,j_1,\ldots,j_r\}=\emptyset$, and consider the palindromic product 
    \begin{equation}\label{eq:D_N3_path}
        \t{a}{\o{b}} = \t{i_{k-1}}{a}\c\t{h}{i_1}\t{h}{\o{l}}\t{l}{j_1}\c\t{j_{r-1}}{b}\c\t{l}{j_1}\t{h}{\o{l}}\t{h}{i_1}\c\t{i_{k-1}}{a}.
    \end{equation}
    Proceeding as before, we set $\b_k=\t{i_{k-1}}{a}$ and $\b_m=\t{i_{m-1}}{i_{m}}\b_{m+1}$ for any $m\in[k-1]$; $\g_0=\t{h}{\o{l}}\b_1$ and $\g_q=\t{j_{q-1}}{j_q}\g_{q-1}$ for any $q\in[r]$; $\delta_{r}=\g_r$ and $\delta_q=\t{j_{q-1}}{j_q}\delta_{q+1}$ for any $q\in[r-1]$; and finally $\omega_0=\t{h}{\o{l}}\delta_1$ and $\omega_m=\t{i_{m-1}}{i_m}\omega_{m-1}$ for any $m\in[k]$.
   We check that 
\begin{equation*}
e\xrightarrow{}\b_k\xrightarrow{}\c\xrightarrow{}\b_1\xrightarrow{}\g_0\xrightarrow{}\c\xrightarrow{}\g_r\xrightarrow{}\delta_{r-1}\xrightarrow{}\c\xrightarrow{}\delta_1\xrightarrow{}\omega_0\xrightarrow{}\c\xrightarrow{}\omega_{k-1}\xrightarrow{}t
\end{equation*}
    is a Bruhat path:
    \begin{itemize}
        \item for $m\in[k-1]$, $\b_{m+1}\1(i_{m-1})=i_{m-1}<a=\b_{m+1}\1(i_m)$, so~\eqref{eq:length_increasing_inv} gives $\b_{m+1}\xrightarrow{\t{i_{m-1}}{i_m}}\b_m$;
        \item $\b_1\1(h)+\b_1\1(l)=a+b>0$, so~\eqref{eq:length_increasing_nsp} gives $\b_1\xrightarrow{\t{h}{\o{l}}}\g_0$;
        \item for any $q\in [r]$, $\g_{q-1}\1(j_{q-1})=\o{a}<j_q=\g_{q-1}\1(j_q)$, so~\eqref{eq:length_increasing_inv} gives $\g_{q-1}\xrightarrow{\t{j_{q-1}}{j_q}}\g_q$;
        \item for any $q\in[r-1]$, $\delta_{q+1}\1(j_{q-1})=j_q<b=\delta_{q+1}\1(j_q)$, so~\eqref{eq:length_increasing_inv} gives $\delta_{q+1}\xrightarrow{\t{j_{q-1}}{j_q}}\delta_q$;
        \item $\delta_1\1(h)+\delta_1\1(l)=\o{l}+b>0$, so~\eqref{eq:length_increasing_nsp} gives  $\delta_1\xrightarrow{\t{h}{\o{l}}}\omega_0$;
        \item for any $m\in[k]$, $\omega_{m-1}\1(i_{m-1})=\o{b}<i_{m-1}=\omega_{m-1}\1(i_m)$, so~\eqref{eq:length_increasing_inv} gives $\omega_{m-1}\xrightarrow{\t{i_{m-1}}{i_m}}\omega_m$.
    \end{itemize}

    If $\{i_0,i_1,\ldots,i_k\}\cap\{j_0,j_1,\ldots,j_r\}\neq\emptyset$, we can assume without loss of generality that $a<b$ and then again consider the product~\eqref{eq:D_N3_path} and see that it identifies a palindromic Bruhat path. 
    In this case, the verification of the length-increasing condition can be a bit tricky, therefore we carry it out explicitly:
    \begin{itemize}
        \item for $m\in[k-1]$, $\b_{m+1}\1(i_{m-1})=i_{m-1}<a=\b_{m+1}\1(i_m)$, so~\eqref{eq:length_increasing_inv} gives $\b_{m+1}\xrightarrow{\t{i_{m-1}}{i_m}}\b_m$;
        \item $\b_1\1(h)=a$ and $\b_1\1(l)\in\{l,h,i_1,\ldots,i_{k-1}\}$, so $\b_1\1(h)+\b_1\1(l)>0$ and~\eqref{eq:length_increasing_nsp} gives $\b_1\xrightarrow{\t{h}{\o{l}}}\g_0$;
        \item for any $q\in [r]$, $\g_{q-1}\1(j_{q-1})=\o{a}$ and if $j_q\notin\{h,i_1,\ldots,i_{k-1},a\}$, then $\g_{q-1}\1(j_q)=j_q$, otherwise we have $l<j_q\leq a$ and $\g_{q-1}\1(j_q)\in\{\o{l},h,i_1,\ldots,i_{k-1}\}$, so in any case $\g_{q-1}\1(j_{q-1})<\g_{q-1}\1(j_q)$ and~\eqref{eq:length_increasing_inv} gives $\g_{q-1}\xrightarrow{\t{j_{q-1}}{j_q}}\g_q$;
        \item for any $q\in[r-1]$, $\delta_{q+1}\1(j_q)=b$ and if $j_q\notin\{h,i_1,\ldots,i_{k-1},a\}$, then $\delta_{q+1}\1(j_{q-1})=j_q$, otherwise we have $\delta_{q+1}\1(j_{q-1})\in \{\o{l},h,i_1,\ldots,i_{k-1}\}$ and in particular if $j_q=i_m$ then $\delta_{q+1}\1(j_{q-1})<j_{q-1}<b=\delta_{q+1}\1(j_q)$, therefore, in any case, $\delta_{q+1}\1(j_{q-1})<\delta_{q+1}\1(j_q)$, so~\eqref{eq:length_increasing_inv} gives $\delta_{q+1}\xrightarrow{\t{j_{q-1}}{j_q}}\delta_q$;
        \item $\delta_1\1(l)=b$ and if $l\notin\{i_1,\ldots,a\}$, then $\delta_1\1(h)=\o{l}$, otherwise we have $\delta_1\1(h)\in\{\o{h},\o{i_1},\ldots,\o{i_{k-1}}\}$ so since we assumed $a<b$, in any case $\delta_1\1(h)+\delta_1\1(l)>0$, and~\eqref{eq:length_increasing_nsp} gives  $\delta_1\xrightarrow{\t{h}{\o{l}}}\omega_0$;
        \item finally, for any $m\in[k]$, $\omega_{m-1}\1(i_{m-1})=\o{b}$ and since we assumed $a<b$, we have $i_c,j_q<b$ for any $c\in[k]$ and $q\in[r-1]$, so $\omega_{m-1}\1(i_{m})>\o{b}=\omega_{m-1}\1(i_{m-1})$ and~\eqref{eq:length_increasing_inv} gives $\omega_{m-1}\xrightarrow{\t{i_{m-1}}{i_m}}\omega_m$. 
    \end{itemize}

 We have provided a palindromic $(\s,\q)$-Bruhat path in every case; thus, the proof is complete.
\end{proof}

\subsection{Proof for type $B$}

In this subsection we consider $\s,\q\in S^B_n$ and conclude the proof of Theorem~\ref{thm:conj_proof} by discussing the cases of reflections of $\Neg$-type and the remaining case of $\Nsp$-type.

\begin{lemma}
    Let $t\in T_B(\s\jb\q)$ be a reflection of $\Neg$-type. Then there exists a palindromic $(\s,\q)$-Bruhat path from $e$ to $t$.
\end{lemma}
\begin{proof}
    Let $t=\t{a}{\o{a}}$ with $a\in \Neg((\s\jb\q)\1)$. 
    Naturally, if $a\in \Neg(\s\1)\cup\Neg(\q\1)$, then $e\xrightarrow{t}t$ is a palindromic $(\s,\q)$-Bruhat path from $e$ to $t$.
    We assume $a\notin \Neg(\s\1)\cup\Neg(\q\1)$, so by Theorem~\ref{thm:join_statistics_B} we have
    $$a\in\{i\in[n]\mid \exists h\in \Neg(\s\1)\cup\Neg(\q\1), (h,i)\in\Inv((\s\jb\q)\1)\},$$
    namely, there exists $h$ such that $\t{h}{\o{h}}\in T_B(\s)\cup T_B(\q)$ and $(h,a)\in\Inv((\s\jb\q)\1)$. 
    By Theorem~\ref{thm:join_statistics_B}, we know there is a chain of inequalities $h=i_0<i_1<\cdots<i_k=a$ such that $(i_{j-1},i_j)\in\Inv(\s\1)\cup\Inv(\q\1)$ for any $j\in[k]$. 
    We consider the following palindromic product
    \begin{equation}\label{eq:path1}
        \t{a}{\o{a}}=\t{a}{i_{k-1}}\t{i_{k-1}}{i_{k-2}}\c\t{i_1}{h}\t{h}{\o{h}}\t{h}{i_1}\c\t{i_{k-2}}{i_{k-1}}\t{i_{k-1}}{a}
    \end{equation}
    and check that it identifies a Bruhat path via \eqref{eq:length_increasing_inv}~and~\eqref{eq:length_increasing_neg} with the same technique we adopted in the proof of Lemma~\ref{lem:path_nsp_D}.
    We set $\b_k=\t{i_{k-1}}{a}$ and $\b_j=\t{i_{j-1}}{i_j}\b_{j+1}$ for any $j\in[k-1]$, and define $\g_0=\t{h}{\o{h}}\b_1$ and $\g_j=\t{i_{j-1}}{i_j}\g_{j-1}$ for any $j\in[k]$.
    So we want to verify that the product \eqref{eq:path1} identifies the following palindromic path:
    $$e\xrightarrow{\t{i_{k-1}}{a}}\b_k\xrightarrow{\t{i_{k-2}}{i_{k-1}}}\b_{k-1}\xrightarrow{}\c\xrightarrow{}\b_1\xrightarrow{\t{h}{\o{h}}}\g_0\xrightarrow{}\c\xrightarrow{\t{i_{k-2}}{i_{k-1}}}\g_{k-1}\xrightarrow{\t{i_{k-1}}{a}}t.$$
    At each step we verify the length-increasing condition:
    \begin{itemize}
        \item for every  $j\in[k-1]$, $\b_{j+1}\1(i_{j-1})=i_{j-1}<a=\b_{j+1}\1(i_j)$, so~\eqref{eq:length_increasing_inv} yields $\b_{j+1}\xrightarrow{\t{i_{j-1}}{i_j}}\b_j$;
        \item $\b_1\1(h)=a>0$, so \eqref{eq:length_increasing_neg} yields $\b_1\xrightarrow{\t{h}{\o{h}}}\g_0$;
        \item finally, for every $j\in [k]$, $\g_{j-1}\1(i_{j-1})=\o{a}<i_{j-1}=\g_{j-1}\1(i_j)$, so~\eqref{eq:length_increasing_inv} yields $\g_{j-1}\xrightarrow{\t{i_{j-1}}{i_j}}\g_j$.
    \end{itemize}
    In particular, we conclude that $\t{a}{\o{a}}\in \overline{T_B(\s)\cup T_B(\q)}$.

   \end{proof}

Now, let $t=\t{a}{\o{b}}\in T_B(\s\jb\q)$ with $a,b\in[n]$; by Theorem~\ref{thm:join_statistics_B}, 
$$\{a,b\}\in \Nsp(\s\1)\cup\Nsp(\q\1)\cup N_1\cup N_2\cup N_3.$$
Clearly, if $\{a,b\}\in\Nsp(\s\1)\cup\Nsp(\q\1)$ then $t=\t{a}{\o{b}}\in T_B(\s)\cup T_B(\q)$ and so $e\xrightarrow{t}t$ is a palindromic $(\s,\q)$-Bruhat path.
Moreover, if $\{a,b\}\in N_2\cup N_3$, it is sufficient to consider the same paths that we provided in the proof of Lemma~\ref{lem:path_nsp_D}, observing that the length-increasing condition still holds, even though the lengths of the vertices may differ when they are considered in $S^B_n$ rather than in $S^D_n$.
Therefore, in what follows we address the remaining  case $\{a,b\}\in N_1$, assuming
\begin{equation}\label{eq:assumption}
    \{a,b\}\notin \Nsp(\s\1)\cup\Nsp(\q\1)\cup N_2\cup N_3.
\end{equation}

\begin{lemma}
    Let $t=\t{a}{\o{b}}\in T_B(\s\jb\q)$ be a reflection of $\Nsp$-type such that $\{a,b\}\in N_1$.
    Then there exists a palindromic $(\s,\q)$-Bruhat path from $e$ to $t$.
\end{lemma}
\begin{proof}
    As a first observation, by Theorem~\ref{thm:join_statistics_B},  assuming $\{a,b\}\in N_1$ is equivalent to  
    $$\{a,b\}\subseteq \Neg(\s\1)\cup\Neg(\q\1)
      \cup \{i\in[n]\mid \exists j\in \Neg(\s\1)\cup\Neg(\q\1), (j,i)\in\Inv((\s\jb\q)\1) \}.$$
    We distinguish three cases according to the cardinality of $\{a,b\}\cap(\Neg(\s\1)\cup\Neg(\q\1))$.
\smallskip

    \textbf{Case 1:} $|\{a,b\}\cap(\Neg(\s\1)\cup\Neg(\q\1))|=2$, so $\t{a}{\o{a}},\t{b}{\o{b}}\in T_B(\s)\cup T_B(\q)$.
    By~\eqref{eq:assumption}, $\{a,b\}$ is a negative sum pair of neither $\s\1$ nor $\q\1$, hence $(a,b)$ or $(b,a)$ is an inversion of either $\s\1$ or $\q\1$. 
    Without loss of generality we suppose $a<b$, so we have $(a,b)\in \Inv(\s\1)\cup \Inv(\q\1)$.
    So the product $\t{a}{\o{b}}=\t{a}{\o{a}}\t{a}{b}\t{a}{\o{a}}$ identifies a palindromic $(\s,\q)$-Bruhat path since
    $$\l_B(\t{a}{\o{b}})=2(b+a)-3>2b-2=\l_B(\t{a}{b}\t{a}{\o{a}})>2a-1=\l_B(\t{a}{\o{a}}).$$

    \textbf{Case 2:} $|\{a,b\}\cap(\Neg(\s\1)\cup\Neg(\q\1))|=1$.
    Recalling that we did not assume any order between $a$ and $b$, we may suppose without loss of generality that $a\in\Neg(\s\1)\cup\Neg(\q\1)$, so $\t{a}{\o{a}}\in T_B(\s)\cup T_B(\q)$. 
    Therefore, by Theorem~\ref{thm:join_statistics_B} we know there exists $h\in\Neg(\s\1)\cup\Neg(\q\1)$ such that $(h,b)\in\Inv((\s\jb\q)\1)$ and there is a chain of inequalities $h=i_0<i_1<\cdots<i_k=b$ such that $(i_{j-1},i_j)\in\Inv(\s\1)\cup\Inv(\q\1)$ for any $j\in[k]$. 
    
    We consider first the case $a\notin\{i_0,i_1,\ldots,i_{k-1}\}$, for which we observe that since $a,h\in\Neg(\s\1)\cup\Neg(\q\1)$, they form a negative sum pair or an inversion in $\s\1$ or $\q\1$.
    If $\t{a}{h}\in T_B(\s)\cup T_B(\q)$, we provide two distinct products depending on how $h$ and $a$ are ordered.
    If $a<h$, we have
    \begin{equation}\label{eq:path_nsp_B_1}
    \t{a}{\o{b}}=\t{b}{i_{k-1}}\t{i_{k-1}}{i_{k-2}}\c\t{i_1}{h}\t{a}{\o{a}}\t{a}{h}\t{a}{\o{a}}\t{h}{i_1}\c\t{i_{k-2}}{i_{k-1}}\t{i_{k-1}}{b},
    \end{equation}
    otherwise, if $h<a$, we modify the central part of the path by swapping $a$ and $h$:
    \begin{equation}\label{eq:path_nsp_B_2}
        \t{a}{\o{b}}=\t{b}{i_{k-1}}\t{i_{k-1}}{i_{k-2}}\c\t{i_1}{h}\t{h}{\o{h}}\t{a}{h}\t{h}{\o{h}}\t{h}{i_1}\c\t{i_{k-2}}{i_{k-1}}\t{i_{k-1}}{b}.
    \end{equation}
    We verify the length-increasing condition via \eqref{eq:length_increasing_inv}~and~\eqref{eq:length_increasing_neg} for the product~\eqref{eq:path_nsp_B_2}, and omit the analogous verification for \eqref{eq:path_nsp_B_1}.
    To do this, we set $\b_k=\t{i_{k-1}}{b}$ and $\b_j=\t{i_{j-1}}{i_j}\b_{j+1}$ for any $j\in[k-1]$; moreover, we define $\g_1=\t{h}{\o{h}}\b_1$, $\g_2=\t{h}{a}\g_1$, $\delta_0=\t{h}{\o{h}}\g_2$ and $\delta_j=\t{i_{j-1}}{i_j}\delta_{j-1}$ for any $j\in[k]$.
    So, we have to verify that 
    $$e\xrightarrow{\t{b}{i_{k-1}}}\b_k\xrightarrow{}\c\xrightarrow{\t{i_1}{h}}\b_1\xrightarrow{\t{h}{\o{h}}}\g_1\xrightarrow{\t{h}{a}}\g_2\xrightarrow{\t{h}{\o{h}}}\delta_0\xrightarrow{\t{h}{i_1}}\delta_1\xrightarrow{}\c\xrightarrow{\t{i_{k-1}}{b}}t$$
    is a Bruhat path:
    \begin{itemize}
        \item for every $j\in[k-1]$, $\b_{j+1}\1(i_{j-1})=i_{j-1}<b=\b_{j+1}\1(i_j)$, so~\eqref{eq:length_increasing_inv} yields $\b_{j+1}\xrightarrow{\t{i_{j-1}}{i_j}}\b_j$;
        \item $\b_1\1(h)=a>0$, so \eqref{eq:length_increasing_neg} yields $\b_1\xrightarrow{\t{h}{\o{h}}}\g_1$;
        \item $\g_1\1(h)=\o{b}<a=\g_1\1(a)$, so~\eqref{eq:length_increasing_inv} yields $\g_1\xrightarrow{\t{h}{a}}\g_2$;
        \item $\g_2\1(h)=a>0$, so \eqref{eq:length_increasing_neg} yields $\g_2\xrightarrow{\t{h}{\o{h}}}\delta_0$;
        \item finally, for every $j\in [k]$, $\delta_{j-1}\1(i_{j-1})=\o{a}<i_{j-1}=\delta_{j-1}\1(i_j)$, so~\eqref{eq:length_increasing_inv} yields $\delta_{j-1}\xrightarrow{\t{i_{j-1}}{i_j}}\delta_j$.
    \end{itemize}
    Now, if $\t{a}{\o{h}}\in T_B(\s)\cup T_B(\q)$, we can consider the following palindromic product:
    $$\t{a}{\o{b}}=\t{b}{i_{k-1}}\t{i_{k-1}}{i_{k-2}}\c\t{i_1}{h}\t{a}{\o{h}}\t{h}{i_1}\c\t{i_{k-2}}{i_{k-1}}\t{i_{k-1}}{b}.$$
    With the notation used for \eqref{eq:path_nsp_B_2}, this product identifies the path
    $$e\xrightarrow{\t{b}{i_{k-1}}}\b_k\xrightarrow{}\c\xrightarrow{\t{i_1}{h}}\b_1\xrightarrow{\t{a}{\o{h}}}\delta_0\xrightarrow{\t{h}{i_1}}\delta_1\xrightarrow{}\c\xrightarrow{\t{i_{k-1}}{b}}t;$$
    therefore, the length-increasing condition has already been verified.

    For every remaining case we provide just a palindromic product without explicitly verifying the length-increasing condition, which can be done with the same technique we have used above. 
    Consider the case $a\in\{i_0,i_1,\ldots,i_{k-1}\}$, i.e. there is a $j\in[k]$ such that $a=i_{j-1}$, so $a=i_{j-1}<i_j<\c<i_{k-1}<b$ and $\t{i_{r-1}}{i_r}\in T_B(\s)\cup T_B(\q)$ for any $r\in\{j,j+1,\ldots,k\}$.
    In this case we consider the following palindromic product:
    $$\t{a}{\o{b}}=\t{a}{\o{a}}\t{a}{i_j}\t{i_j}{i_{j+1}}\c\t{i_{k-1}}{b}\t{i_{k-1}}{i_{k-2}}\c\t{i_j}{a}\t{a}{\o{a}}.$$

    \textbf{Case 3:} $|\{a,b\}\cap(\Neg(\s\1)\cup\Neg(\q\1))|=0$. By Theorem~\ref{thm:join_statistics_B} there exist $h,l\in\Neg(\s\1)\cup\Neg(\q\1)$ such that $(h,a),(l,b)\in\Inv((\s\jb\q)\1)$; moreover, we have two chains of inequalities $h=i_0<i_1<\cdots<i_k=a$ and $l=j_0<j_1<\cdots<j_r=b$ such that $(i_{m-1},i_m),(j_{q-1},j_q)\in\Inv(\s\1)\cup\Inv(\q\1)$ for any $m\in[k]$ and $q\in[r]$. 
    Suppose $\{i_0,i_1,\ldots,i_k\}\cap\{j_0,j_1,\ldots,j_r\}\neq\emptyset$ and let $i_m=j_q$ be the maximal element of this intersection.
    In this case we write $\t{a}{\o{b}}$ as the following palindromic product:
    \begin{align*}
        \t{a}{\o{b}}&=\t{a}{i_{k-1}}\t{i_{k-1}}{i_{k-2}}\c\t{i_1}{h}\t{h}{\o{h}}\t{h}{i_1}\c\t{i_{m-1}}{i_m}\t{i_m}{j_{q+1}}\c\t{j_{r-2}}{j_{r-1}}\cdot\\
        &\cdot\t{j_{r-1}}{b}\t{j_{r-1}}{j_{r-2}}\c\t{j_{q+1}}{i_m}\t{i_m}{i_{m-1}}\c\t{i_1}{h}\t{h}{\o{h}}\t{h}{i_1}\c\t{i_{k-2}}{i_{k-1}}\t{i_{k-1}}{a}.
    \end{align*}
    Suppose instead $\{i_0,i_1,\ldots,i_k\}\cap\{j_0,j_1,\ldots,j_r\}=\emptyset$. 
    Then, since $h,l\in\Neg(\s\1)\cup\Neg(\q\1)$, they form a negative sum pair or an inversion of $\s\1$ or $\q\1$. 
    In the case $\t{h}{\o{l}}\in T_B(\s)\cup T_B(\q)$, a palindromic $(\s,\q)$-Bruhat path is given by the following product:
    \begin{align*}
        \t{a}{\o{b}}&=\t{a}{i_{k-1}}\t{i_{k-1}}{i_{k-2}}\c\t{i_1}{h}\t{b}{j_{r-1}}\t{j_{r-1}}{j_{r-2}}\c\t{j_1}{l}\cdot\\
        &\cdot\t{h}{\o{l}}\t{l}{j_1}\c\t{j_{r-2}}{j_{r-1}}\t{j_{r-1}}{b}\t{h}{i_1}\c\t{i_{k-2}}{i_{k-1}}\t{i_{k-1}}{a}.
    \end{align*}
    If instead $\t{h}{l}\in T_B(\s)\cup T_B(\q)$, we distinguish two possibilities: if $h<l$, then we take the palindromic product 
    \begin{align*}
        \t{a}{\o{b}}=&\t{a}{i_{k-1}}\t{i_{k-1}}{i_{k-2}}\c\t{i_1}{h}\t{b}{j_{r-1}}\t{j_{r-1}}{j_{r-2}}\c\t{j_1}{l}\t{h}{\o{h}}\t{h}{l}\cdot\\
        &\cdot\t{h}{\o{h}}\t{l}{j_1}\c\t{j_{r-2}}{j_{r-1}}\t{j_{r-1}}{b}\t{h}{i_1}\c\t{i_{k-2}}{i_{k-1}}\t{i_{k-1}}{a};
    \end{align*}
    if $l<h$, we slightly modify this path to
    \begin{align*}
        \t{a}{\o{b}}=&\t{a}{i_{k-1}}\t{i_{k-1}}{i_{k-2}}\c\t{i_1}{h}\t{b}{j_{r-1}}\t{j_{r-1}}{j_{r-2}}\c\t{j_1}{l}\t{l}{\o{l}}\t{h}{l}\cdot\\
        &\cdot\t{l}{\o{l}}\t{l}{j_1}\c\t{j_{r-2}}{j_{r-1}}\t{j_{r-1}}{b}\t{h}{i_1}\c\t{i_{k-2}}{i_{k-1}}\t{i_{k-1}}{a}.
    \end{align*}
\end{proof}

The proof of Conjecture~\ref{conjecture} for the group of signed permutations $S^B_n$ is complete, since we have proved that for any reflection $t\in T_B(\s\jb\q)$ there exists a $(\s,\q)$-Bruhat path from $e$ to $t$, i.e. $T_B(\s\jb\q)\subseteq\overline{T_B(\s)\cup T_B(\q)}$, and Theorem~\ref{thm:TL_preclosed} guarantees the reverse inclusion.

We conclude this article with two examples illustrating the statement of the conjecture.

\begin{figure}[h!]
    \begin{minipage}[c]{0.4\linewidth}
        \includegraphics[scale=0.8]{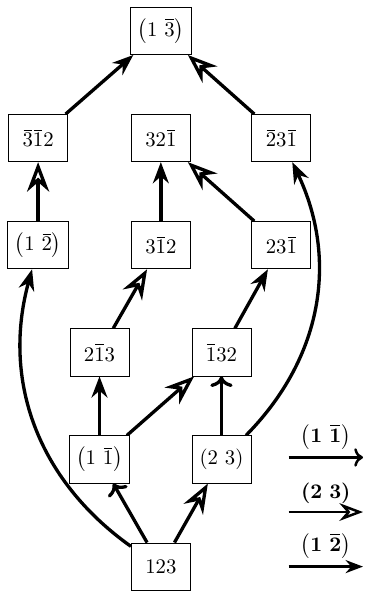}
    \end{minipage}
    \begin{minipage}[c]{0.55\linewidth}
        \includegraphics[scale=0.8]{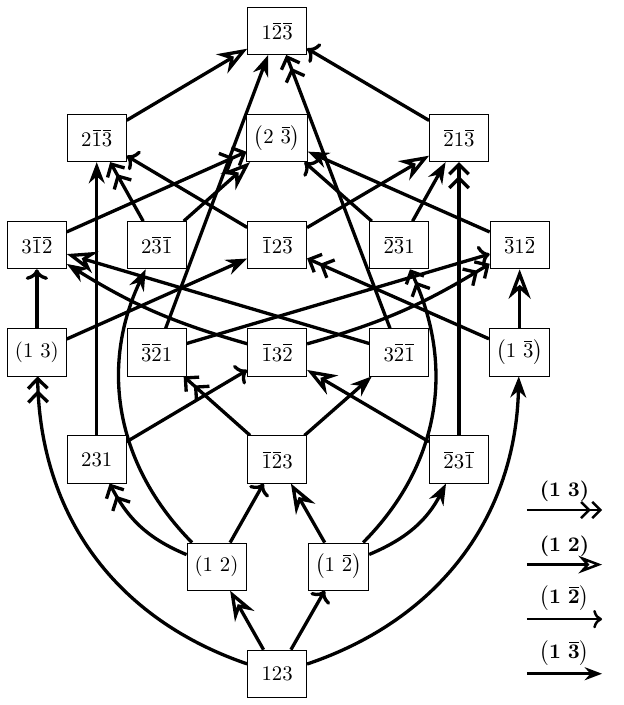}    
    \end{minipage}
    
    \caption{All $(\s,\q)$-Bruhat paths from Example~\ref{exp:Bruhat} (left) and Example~\ref{exp:BruhatD} (right).}
    \label{fig:Bruhat}
    \end{figure}

\begin{example}\label{exp:Bruhat}
    Let $\s=2\o{1}3$ and $\q=\o{1}32$ be the signed permutations of Example~\ref{exp:stat}(1). In the Hasse diagram in Figure~\ref{fig:Hasse}, $\s$, $\q$, and their join $\s\jb\q\!=\!32\o{1}$ are highlighted. 
    Now, their left-reflection sets are, respectively, $T_B(\s)=\{\t{1}{\o{1}},\t{1}{\o{2}}\}$, $T_B(\q)=\{\t{1}{\o{1}},\t{2}{3}\}$ and 
    $T_B(\s\jb\q)=\{\t{2}{3},\t{1}{\o{1}},\t{1}{\o{2}},\t{1}{\o{3}}\}$. To verify the conjecture we need to check that $T_B(\s\jb\q)=\overline{T_B(\s)\cup T_B(\q)}$. 
    Trivially, by definition,
    $$T_B(\s)\cup T_B(\q)\subseteq \overline{T_B(\s)\cup T_B(\q)}.$$
    Furthermore, we see that $\t{1}{\o{3}}\in \overline{T_B(\s)\cup T_B(\q)}$, since there is the following $(\s,\q)$-Bruhat path
    $$123\xrightarrow{\t{2}{3}}132\xrightarrow{\t{1}{\o{2}}}\o{2}3\o{1}\xrightarrow{\t{2}{3}}\o{3}2\o{1}=\t{1}{\o{3}},$$
    and this shows that $T_B(\s\jb\q)\subseteq \overline{T_B(\s)\cup T_B(\q)}$. To check the reverse inclusion, we need to consider all $(\s,\q)$-Bruhat paths and verify that the only reflections occurring as their vertices are the elements of $T_B(\s\jb\q)$. 
    In Figure~\ref{fig:Bruhat}, we show all these paths and observe that they reach only the reflections $\t{2}{3},\t{1}{\o{1}},\t{1}{\o{2}}$ and $\t{1}{\o{3}};$ therefore, the conjecture is verified for $\s$ and $\q$. 
\end{example}

\begin{example}\label{exp:BruhatD}
    Let $\s=231$ and $\q=\o{2}3\o{1}$ be the even signed permutations highlighted in Figure~\ref{fig:HasseD}, together with their join $\s\jd\q=1\o{3}\o{2}$. 
    Their left-reflection sets are $T_D(\s)=\{\t{1}{2},\t{1}{3}\}$, $T_D(\q)=\{\t{1}{\o{2}},\t{1}{\o{3}}\}$ and $T_D(\s\jd\q)=\{\t{1}{2},\t{1}{3},\t{1}{\o{2}},\t{1}{\o{3}},\t{2}{\o{3}}\}$. To verify the conjecture we need to check that $T_D(\s\jd\q)=\overline{T_D(\s)\cup T_D(\q)}$. 
    Trivially, by definition,
    $$T_D(\s)\cup T_D(\q)\subseteq \overline{T_D(\s)\cup T_D(\q)}.$$
    Furthermore, we see that $\t{2}{\o{3}}\in \overline{T_D(\s)\cup T_D(\q)}$, since there is the following $(\s,\q)$-Bruhat path
    $$123\xrightarrow{\t{1}{2}}213\xrightarrow{\t{1}{\o{3}}}2\o{3}\o{1}\xrightarrow{\t{1}{2}}1\o{3}\o{2}=\t{2}{\o{3}},$$
    and this shows that $T_D(\s\jd\q)\subseteq \overline{T_D(\s)\cup T_D(\q)}$. To check the reverse inclusion, we need to consider all $(\s,\q)$-Bruhat paths and verify that the only reflections occurring as their vertices are the elements of $T_D(\s\jd\q)$. 
    In Figure~\ref{fig:Bruhat}, we show all these paths and observe that they only reach the reflections $\t{1}{2},\t{1}{3},\t{1}{\o{2}},\t{1}{\o{3}}$ and $\t{2}{\o{3}}$; therefore, the conjecture is verified for $\s$ and $\q$. 
\end{example}

\section{Final remarks and AI disclosure}\label{sec:remarks}

A preliminary version of this work appeared in~\cite{BP_Gascom26}. After completing the present paper, we became aware of two subsequent preprints that prove Dyer's conjecture independently and in substantially more general settings. In the first, Lim~\cite{Lim} proves the conjecture for finite Coxeter groups of simply laced type using a root-theoretic approach and introduces a general algorithm for computing joins based on palindromic Bruhat preclosure. When specialized to types $B$ and $D$, this algorithm yields procedures equivalent to ours. The second~\cite{GPX}, by Gao, Peng, and Xu, proves a stronger and more general version of Dyer's conjecture for joins of biclosed sets in the extended weak order. Their proof is completely type-independent and is formulated in terms of root systems, biclosed sets, closure operators, and Bruhat reachability.

The perspective adopted in the present paper is fundamentally different. Rather than working in the framework of root systems, we focus on the combinatorics of signed permutations in types $B$ and $D$. Our main results provide constructive algorithms and explicit combinatorial descriptions of joins in terms of the statistics $\Inv$, $\Neg$, and $\Nsp$. These results lead to explicit constructions of palindromic Bruhat paths. As a consequence, Dyer's conjecture for types $B$ and $D$ is recovered.

We note that, in the two aforementioned preprints, the authors explicitly acknowledge the use of artificial-intelligence tools in the discovery and development of their results. In contrast, all mathematical results contained in the present paper were obtained independently, without the use of AI-assisted research methods, and before the widespread use of such technologies. Artificial-intelligence tools were employed only for limited editorial purposes, such as  proofreading and improving the English language of the manuscript.

\bibliographystyle{amsplain}
\bibliography{typeBD}

@book {bjorner2005combinatorics,
        AUTHOR = {Bj{\"o}rner, A. and Brenti, F.},
         TITLE = {Combinatorics of {C}oxeter Groups},
        SERIES = {Graduate Texts in Mathematics},
        VOLUME = {231},
          YEAR = {2005},
     PUBLISHER = {Springer},
         PAGES = {443--551},
           DOI = {10.1007/3-540-27596-7}}

@article {markowsky1994permutation,
        AUTHOR = {Markowsky, G.},
         TITLE = {Permutation lattices revised},
       JOURNAL = {Mathematical Social Sciences},
        VOLUME = {27},
          YEAR = {1994},
        NUMBER = {1},
         PAGES = {59--72},
     PUBLISHER = {Elsevier}}

@article {dyer_2019, 
        AUTHOR = {Dyer, M.}, 
         TITLE = {On the Weak Order of {C}oxeter Groups},
       JOURNAL = {Canadian Journal of Mathematics}, 
        VOLUME = {71},
          YEAR = {2019},
        NUMBER = {2},
         PAGES = {299-336},
           DOI = {10.4153/CJM-2017-059-0},
     PUBLISHER = {Canadian Mathematical Society}}

@article{barkley2023affine,
      AUTHOR = {Barkley, G. T. and Speyer, D. E.},
      EPRINT = {},
  EPRINTTYPE = {arXiv},
       TITLE = {Affine extended weak order is a lattice},
        JOURNAL = {to appear in Transactions of the American Mathematical Society. Preprint: arXiv:2311.05737},
        YEAR = {2023}}

@book {Humphreys,
        AUTHOR = {Humphreys, J. E.},
         TITLE = {Reflection groups and {C}oxeter groups},
        VOLUME = {29},
          YEAR = {1990},
        NUMBER = {3},
         PAGES = {xii+204},
       ADDRESS = {Cambridge},
     PUBLISHER = {Cambridge University Press},
        SERIES = {Cambridge Studies in Advanced Mathematics},
}

@article {BP_JOC,
    AUTHOR = {Biagioli, R. and Perrone, L.},
     TITLE = {On a conjecture of {D}yer on the join in the weak order of a
              {C}oxeter group},
   JOURNAL = {Journal of Combinatorics},
    VOLUME = {17},
      YEAR = {2026},
    NUMBER = {4},
     PAGES = {507--525},
      ISSN = {2156-3527,2150-959X},
      DOI = {10.4310/joc.260511230537},
      URL = {https://doi.org/10.4310/joc.260511230537},
}

@article{Yu2024,
    TITLE = {The weak order on the hyperoctahedral group and the monomial basis for the {H}opf algebra of signed permutations},
    JOURNAL = {Discrete Mathematics},
    VOLUME = {347},
    NUMBER = {6},
    PAGES = {113942},
    YEAR = {2024},
    DOI = {10.1016/j.disc.2024.113942},
    AUTHOR = {Yu, H.},
}

@article{dermenjian2025bruhatpreclosure,
      TITLE = {Bruhat Preclosure}, 
      AUTHOR = {Dermenjian, A.},
      JOURNAL = {Preprint: arXiv:2512.08711},
      YEAR = {2025},
      EPRINT = {2512.08711},
      EPRINTTYPE = {arXiv},
}

@manual{sagemath,
  KEY          = {SageMath},
  AUTHOR       = {{The Sage Developers}},
  TITLE       = {{S}age{M}ath, {V}ersion 10.6.beta3},
  NOTE        = {{\tt https://www.sagemath.org}},
  YEAR         = {2025},
}

@inproceedings {BP_Gascom26,
    AUTHOR = {Biagioli, R. and Perrone, L.},
     TITLE = {Computing joins in the weak order of type {$B$} {C}oxeter
              groups: an algorithmic approach},
 BOOKTITLE = {Proceedings of the 14th edition of the conference on {R}andom
              {G}eneration of {C}ombinatorial {S}tructures},
    SERIES = {Electronic Proceedings in Theoretical Computer Science (EPTCS)},
    VOLUME = {445},
     PAGES = {21--28},
 PUBLISHER = {EPTCS},
      YEAR = {2026},
      DOI = {10.4204/eptcs.445.4},
      URL = {https://doi.org/10.4204/eptcs.445.4},
}

@article{Lim,
      TITLE = {On Inversion Sets Of Joins In Weak {B}ruhat Order}, 
      AUTHOR = {Lim, M. Y.},
      YEAR = {2026},
      JOURNAL = {Preprint: arXiv:2609.25395},
      EPRINTTYPE = {arXiv},
}

@article{GPX,
      TITLE = {Bounded Joins of Biclosed Sets}, 
      AUTHOR = {Gao, Y. and Peng, Y. and Xu, H.},
      YEAR = {2026},
      JOURNAL = {Preprint: arXiv:2609.27253},
      EPRINTTYPE = {arXiv},
}

@article{barkley2026extendedweakorderrank,
      title={Extended weak order in all rank three {C}oxeter groups}, 
      author={Barkley, G. T. and Defant, C. and Hersh, P. and McCammond, J. and McConville, T. and Speyer, D. E.},
      year={2026},
      eprint={2610.38849},
      archivePrefix={arXiv},
      primaryClass={math.CO},
      JOURNAL = {Preprint: arXiv:2610.38849},
      url={https://arxiv.org/abs/2610.38849}, 
}

\end{document}